\documentclass[11pt,reqno]{amsart}
\usepackage{geometry}
\usepackage{enumitem}
\usepackage{amsmath}
\usepackage{amssymb}
\usepackage{amsthm}
\usepackage{amsfonts}
\usepackage[dvipsnames]{xcolor}
\usepackage{mathtools}
\usepackage{mathrsfs}
\usepackage{hyperref}

\hypersetup{colorlinks=true, urlcolor=blue, linkcolor=purple, citecolor=blue}

\usepackage{framed}
\newif\ifshowchanges
\showchangestrue
\ifshowchanges
  \newenvironment{chgbar}%
    {\begingroup\color{red}%
     \MakeFramed{\FrameRestore}}%
    {\endMakeFramed\endgroup\normalcolor}
  
\else

\fi

\newcommand{\SL}{\mathrm{SL}}

\newcommand{\X}{\mathcal{X}}
\newcommand{\R}{\mathbb{R}}
\newcommand{\Z}{\mathbb{Z}}
\newcommand{\Q}{\mathbb{Q}}
\newcommand{\N}{\mathbb{N}}
\newcommand{\e}{\varepsilon}
\newcommand{\vol}{\mathrm{vol}}

\newcommand{\rS}{\mathscr{S}}
\DeclareMathOperator{\sign}{sign}

\newcommand{\sm}{\setminus}

\newcommand{\rC}{\mathscr{C}}

\newcommand{\rJ}{\mathscr{J}}
\newcommand{\rD}{\mathscr{D}}
\newcommand{\rL}{\mathscr{L}}

\theoremstyle{plain}
\newtheorem{thm}{Theorem}[section]
\newtheorem{lem}[thm]{Lemma}
\newtheorem{prop}[thm]{Proposition}
\newtheorem{cor}[thm]{Corollary}
\theoremstyle{definition}
\newtheorem{defn}[thm]{Definition}

\theoremstyle{remark}
\newtheorem{rem}[thm]{Remark}

\title{Lattice points in polygons: discrepancy spectrum and Hausdorff dimension}

\author{Gaurav Aggarwal}
\address{\textbf{Gaurav Aggarwal} \\
	Institut f\"ur Mathematik, Universit\"at Z\"urich, 8057 Z\"urich, Switzerland}
\email{gaurav.aggarwal@math.uzh.ch}

\author{Alexander Gorodnik}
\address{\textbf{Alexander Gorodnik} \\
	Institut f\"ur Mathematik, Universit\"at Z\"urich, 8057 Z\"urich, Switzerland}
\email{alexander.gorodnik@math.uzh.ch}

\date{\today}
\thanks{G.~A. and A.~G. gratefully acknowledge support from the SNF grant 200020--212617.}

\begin{document}
	
	\begin{abstract}
We study the fluctuations of the number of lattice points in dilates of a convex polygon.
For almost every unimodular lattice in the plane, we establish a Khinchin-type dichotomy for the critical scale, namely, the scale on which the normalized discrepancy
oscillates between $-\infty$ and $+\infty$, showing that the classical upper bound going back to Khinchin is essentially sharp.
We also compute the Hausdorff dimension of the exceptional sets of lattices with polynomially large discrepancy.
The proofs combine an exact analysis of fractional-part sums with the metric theory of continued fractions
and the Mass Transference Principle.
	\end{abstract}
	
	\maketitle
	
	\setcounter{tocdepth}{1}
	\tableofcontents
	
	\section{Introduction}
	
	Let $B$ be a closed convex polygon containing the origin in its interior and $\Lambda$
	a unimodular lattice in $\R^2$. Then for every $t\ge 1$,
	\begin{equation}\label{eq:gauss}
	\#(\Lambda\cap tB)=t^{2}\vol(B)+O_{B,\Lambda}(t).
	\end{equation}
	We are interested in fluctuations of the discrepancy:
	$$
	E(\Lambda,t)\ :=\ \#(\Lambda\cap tB)-t^{2}\vol(B).
	$$
	\begin{defn}\label{def:spectrum}
		Let $\phi$ be a positive continuous function, defined for all sufficiently large $t$, with $\phi(t)\to\infty$ as $t\to\infty$.
		The \emph{discrepancy spectrum on the scale $\phi$} (with respect to $B$) is
		\[
		\rS_\phi(\Lambda)\ :=\ \bigl\{\text{limit points of } E(\Lambda,t)/\phi(t)\text{ as }t\to+\infty\bigr\}
		\ \subseteq\ [-\infty,+\infty].
		\]
		For $\gamma>0$ we write $\rS^\gamma(\Lambda):=\rS_\phi(\Lambda)$ with $\phi(t)=t^\gamma$.
	\end{defn}

The discrepancy spectrum $\rS_\phi(\Lambda)$ is always a closed interval (see Lemma~\ref{prop:interval}).

It follows from \eqref{eq:gauss} that $\rS^1(\Lambda)$
is bounded for all $\Lambda$. More precise information depends on how
the lattice $\Lambda$ aligns with the sides of the polygon $B$.
Let $\nu_1,\ldots,\nu_M$ be the outward unit normals of the sides of $B$. When $\Lambda\cap\nu_i^\perp\ne \{0\}$ for some $i$,
the lattice points lying on the boundary give a significant contribution
and along a subsequence $t_k\to\infty$,
$$
|E(\Lambda,t_k)|\gg t_k,
$$
so that 
$$
\rS^1(\Lambda)\ne\{0\}.
$$
On the other hand, the discrepancy can be much smaller when the sides of the polygon are in
general position. This phenomenon goes back to works of Hardy--Littlewood \cite{hl1,hl2},  Hecke \cite{hecke}, and Ostrowski \cite{ost}, who studied
the asymptotics of lattice points in triangles and related problems
involving averages of fractional-part sums.
For instance, it was discovered that for
lattice points in right-angled triangles, the error term is $O(\log t)$ when the
slope of the hypotenuse is badly approximable. Khinchin \cite[Sect.~4, Satz, p.~302]{Khi} showed that for every
closed polygon $B$ and almost every rotation $k\in\mathrm{SO}(2)$,
\begin{equation}\label{eq:khi}
\#(\Z^2\cap t\,kB)=t^{2}\vol(B)+O\bigl((\log t)^{1+\e}\bigr),\qquad \e>0.
\end{equation}
In fact, the original Khinchin argument combined with 
the modern bound \cite[Cor.~2]{DV} on the sums of digits of continued fractions gives
\begin{equation}\label{eq:khi2}
\#(\Z^2\cap t\,kB)=t^{2}\vol(B)+O\bigl((\log t)(\log\log t)^{1+\e}\bigr),\qquad \e>0,
\end{equation}
for almost all rotations $k$.
Using Fubini's theorem, this implies that for almost all unimodular lattices $\Lambda$,
\begin{equation}\label{eq:upper}
	E(\Lambda,t)=O\bigl(\log t(\log\log t)^{1+\e}\bigr),\qquad \e>0,
\end{equation}
in particular,
$$
\rS^\gamma(\Lambda)=\{0\}\quad\hbox{ for all $\gamma>0$.}
$$
Further analysis of the discrepancy for polygons 
was carried out by Skriganov \cite{Skr93,Skr98} and Borda \cite{Bor}.
Similar mechanisms also appear in the theory of irregularities of distribution: a suitably rotated and rescaled copy of $\Z^2$, for which the slopes of the sides are badly approximable, gives $N$-point sets in $[0,1]^2$ whose discrepancy with respect to all convex polygons with sides in finitely many prescribed directions is $O(\log N)$ \cite[Th.~1]{CT}, and this order is optimal \cite[Th.~2]{BC}.

Throughout the paper, we denote by
$$
\X\simeq\SL_2(\R)/\SL_2(\Z)
$$
the space of unimodular lattices in $\R^2$.

Our work was motivated by the paper \cite{AW} of Agin and Weiss, who studied the Dirichlet spectrum in Diophantine approximation. However, in the end it turned out that the mechanism
which produces rich behavior of $E(\Lambda,t)$ is quite different.
Our first main result gives a full characterization, for almost all lattices, of the scales on which the discrepancy spectrum is full and of those on which it is trivial.

\begin{thm}[Khinchin-type dichotomy]\label{thm:ae}
	Let $B$ be a closed convex polygon containing the origin in its interior,  $\psi:[1,\infty)\to(0,\infty)$ be a
	continuous nondecreasing function such that
	\begin{equation}\label{eq:psi}
	\psi(2x)=O(\psi(x))\qquad\hbox{for all sufficiently large $x$,}
	\end{equation}
	and $\phi(t):=\psi(\log t)\log t$.
	\begin{enumerate}
	\item[(a)] If
	\begin{equation}\label{eq:psisum}
	\sum_{n\ge1}\frac{1}{n\,\psi(n)}=\infty,
	\end{equation}
	then 
	$$
	\hbox{$\rS_\phi(\Lambda)=[-\infty,+\infty]$}\qquad \hbox{for almost all $\Lambda\in\X$.}
	$$
	\item[(b)] If
	$$
	\sum_{n\ge1}\frac{1}{n\,\psi(n)}<\infty,
	$$
	then 
	$$
	\hbox{$\rS_\phi(\Lambda)=\{0\}$}\qquad \hbox{for almost all $\Lambda\in\X$.}
	$$
	\end{enumerate}
\end{thm}

For example, when $\psi(x)=\log x$ for large $x$, the theorem gives that with
$\phi(t)=\log t\,\log\log t$,
$$
\rS_\phi(\Lambda)=[-\infty,+\infty]\qquad\hbox{for almost all $\Lambda\in\X$,}
$$
and the case $\psi(x)=(\log x)^{1+\e}$ for large $x$, $\e>0$, gives, with $\phi(t)=\log t(\log\log t)^{1+\e}$,
$$
\rS_\phi(\Lambda)=\{0\}\qquad\hbox{for almost all $\Lambda\in\X$.}
$$
This means that $E(\Lambda,t)=o\bigl(\log t(\log\log t)^{1+\e}\bigr)$.

\medskip

By \eqref{eq:upper}, for every $\gamma>0$ the set of lattices $\Lambda$ with $\rS^\gamma(\Lambda)\ne\{0\}$ is a null
set. Nonetheless, it turns out that such lattices are abundant.
We define the \emph{discrepancy exponent} of a lattice $\Lambda\in\X$ (with respect to $B$) as
$$
\eta(\Lambda):=\sup\bigl\{\gamma>0:\ \rS^\gamma(\Lambda)=[-\infty,+\infty]\bigr\},
$$
and $\eta(\Lambda):=0$ if there is no such $\gamma$.
Since $\rS^1(\Lambda)$ is bounded, we have $0\le\eta(\Lambda)\le1$, and by Theorem~\ref{thm:ae}, $\eta(\Lambda)=0$ for
almost all $\Lambda\in\X$.
For $0<\gamma<1$, we denote by $\X(\gamma)$ the set of lattices with \emph{exact discrepancy growth} $t^\gamma$:
$$
\X(\gamma):=\bigl\{\Lambda\in\X:\ \rS^\gamma(\Lambda)=[-\infty,+\infty]\ \hbox{and}\ \rS^{\gamma'}(\Lambda)=\{0\}\ \hbox{for all $\gamma'>\gamma$}\bigr\}.
$$

We denote by $\X^{\otimes}$ the set of lattices that have no nonzero vectors parallel to the sides of $B$:
\begin{equation}\label{eq:Xotimes}
\X^{\otimes}:=\{\Lambda\in\X:\ \Lambda\cap\nu_i^\perp=\{0\}\ \hbox{for all $i$}\}.
\end{equation}
It is natural to analyze the lattices $\Lambda\notin\X^{\otimes}$ separately. For them the discrepancy behaves in a particular way
since whole rows of lattice points enter $tB$ at once.
In this case, the discrepancy spectrum is completely described on all scales $\phi(t)=o(t)$.

\begin{prop}[Polygons with rational sides]\label{prop:nonotimes}
Let $\Lambda\in\X\sm\X^{\otimes}$, and let $\phi$ be as in Definition~\ref{def:spectrum} with $\phi(t)=o(t)$. Then
$\rS_\phi(\Lambda)=[-\infty,+\infty]$. In particular, $\rS^\gamma(\Lambda)=[-\infty,+\infty]$ for all $\gamma\in(0,1)$,
and $\eta(\Lambda)=1$.
\end{prop}

When all vertices of $B$ are rational with respect to $\Lambda$, the counting function $\#(\Lambda\cap tB)$ is described by
Ehrhart theory for rational and real dilates \cite{Lin,BER,CC}, and
it seems possible to deduce 
Proposition~\ref{prop:nonotimes} from such exact formulas.
However, to our knowledge, the general case, in which some of the sides of $B$ are not parallel to vectors of $\Lambda$,
has not been analyzed.
We give a short self-contained proof of Proposition~\ref{prop:nonotimes} in Section~\ref{sec:nonotimes}.

\medskip

Our second main result computes the Hausdorff dimension of sets of lattices with prescribed discrepancy behavior on a polynomial scale.
Since $\dim_H(\X\sm\X^{\otimes})=2$,
the corresponding lattices are negligible in parts (a)--(c) of the following theorem. We restrict to $\X^{\otimes}$ in (d), since $\eta(\Lambda)=1$ for all $\Lambda\in\X\sm\X^{\otimes}$
by Proposition~\ref{prop:nonotimes}.

\begin{thm}[Hausdorff dimension of exceptional lattices]\label{thm:hd}
For $0<\gamma<1$, we set
$d(\gamma):=4-\frac{2}{2-\gamma}$, and let
$B$ be a closed convex polygon containing the origin in its interior. Then
\begin{enumerate}
\item[(a)] $\dim_H\bigl\{\Lambda\in\X:\ \rS^\gamma(\Lambda)\ne\{0\}\bigr\}=\dim_H\bigl\{\Lambda\in\X:\ \rS^\gamma(\Lambda)=[-\infty,+\infty]\bigr\}=d(\gamma)$.
\item[(b)] $\dim_H\{\Lambda\in\X:\ \eta(\Lambda)=\gamma\}=\dim_H\{\Lambda\in\X:\ \eta(\Lambda)\ge\gamma\}=d(\gamma)$.
\item[(c)] $\dim_H\X(\gamma)=d(\gamma)$.
\item[(d)] $\dim_H\{\Lambda\in\X^{\otimes}:\ \eta(\Lambda)=1\}=2$.
\end{enumerate}
\end{thm}

\begin{rem}\label{rem:incl}
The sets in Theorem~\ref{thm:hd} are related by the inclusions
\begin{gather}
\X(\gamma)\subset\{\rS^\gamma=[-\infty,+\infty]\}\subset\{\rS^\gamma\ne\{0\}\},\label{eq:inc1}\\
\X(\gamma)\subset\{\eta=\gamma\}\subset\{\eta\ge\gamma\}\subset\{\rS^{\gamma'}\ne\{0\}\}\quad\hbox{for all $\gamma'\in(0,\gamma)$,}\label{eq:inc}\\
\{\Lambda\in\X^{\otimes}:\ \eta(\Lambda)=1\}\subset\{\eta\ge\gamma\}\quad\hbox{for all $\gamma\in(0,1)$.}\label{eq:inc2}
\end{gather}
Therefore, Theorem~\ref{thm:hd} follows from the three estimates
$$
\dim_H\{\rS^\gamma\ne\{0\}\}\le d(\gamma),\qquad \dim_H\X(\gamma)\ge d(\gamma),\qquad
\dim_H\{\Lambda\in\X^{\otimes}:\ \eta(\Lambda)=1\}\ge 2,
$$
which are proved in Section~\ref{sec:hd}.
\end{rem}

\begin{rem}\label{rem:local}
The proofs of Theorems~\ref{thm:ae} and~\ref{thm:hd} give slightly more: both theorems hold
on the orbits of the upper triangular group through all but finitely many rotations.
Write $\SL_2(\R)=KAN$, where $K=\mathrm{SO}(2)$, $A$ is the group of diagonal matrices with positive diagonal entries,
and $N$ is the group of upper triangular unipotent matrices. Fix $k\in K$ such that its first column $ke_1$
is parallel neither to a side of $B$ nor to the segment joining the origin to the midpoint of a side
(see~\eqref{eq:nondeg}); this excludes only finitely many $k$. Then:
\begin{enumerate}
\item[(i)] Theorem~\ref{thm:ae} holds with ``for almost all $\Lambda\in\X$'' replaced by
``for $\Lambda=kh\Z^2$ with almost all $h\in AN$'';
\item[(ii)] for every nonempty open set $\mathcal O\subset AN$, Theorem~\ref{thm:hd} holds with each set
$\mathcal Z\subset\X$ appearing there replaced by $\{h\in\mathcal O:\ kh\Z^2\in\mathcal Z\}$ and with every
dimension reduced by one. For example,
\[
\dim_H\bigl\{h\in\mathcal O:\ kh\Z^2\in\X(\gamma)\bigr\}=d(\gamma)-1 .
\]
\end{enumerate}
Consequently, the formulas of Theorem~\ref{thm:hd} hold \emph{locally} in $\X$: for every nonempty open set
$\mathcal O'\subset\X$,
\[
\dim_H\bigl(\mathcal O'\cap\X(\gamma)\bigr)=d(\gamma),
\]
and similarly for the other sets in Theorem~\ref{thm:hd}.
\end{rem}

\begin{rem}\label{rem:dioph}
As expected, the counting estimate depends on the Diophantine properties of the sides of $B$ with respect to the lattice $\Lambda$.
Let us indicate this point more explicitly.
In the proof, we associate to the $i$-th side of $B$ a parameter $\vartheta_i=\vartheta_i(\Lambda)$ and decompose the discrepancy of $\Lambda\in\X^{\otimes}$ as
\begin{equation}\label{eq:Edecomp}
E(\Lambda,t)=\pm E_1(\Lambda,t)\pm \cdots \pm E_M(\Lambda,t)+O(1),
\end{equation}
where the behavior of $E_i(\Lambda,t)$ is governed by the Diophantine properties of $\vartheta_i$.
 For $\tau\ge1$, we denote by
\begin{equation}\label{eq:w1}
\rJ(\tau):=\bigl\{z\in\R:\ \|qz\|<q^{-\tau}\ \hbox{for infinitely many $q\in\N$}\bigr\}
\end{equation}
the set of well-approximable numbers. By the theorem of Jarn\'ik and Besicovitch \cite[Chapter~5]{Bugbook},
\begin{equation}\label{eq:w2}
\dim_H\rJ(\tau)=2/(1+\tau).
\end{equation}
Let $\tau_D(z):=\sup\{\tau:\ z\in\rJ(\tau)\}$ be the Diophantine exponent of $z$. 
Theorem~\ref{thm:hd} may thus be viewed as an analogue of the Jarn\'ik--Besicovitch theorem. Set
$$
\tau:=1/(1-\gamma),\qquad\hbox{so that}\qquad d(\gamma)=2+2/(1+\tau)=2+\dim_H\rJ(\tau).
$$
Then the sets $\{\rS^\gamma\ne\{0\}\}$ and $\{\rS^\gamma=[-\infty,+\infty]\}$ correspond to $\rJ(\tau)$;
the sets $\{\eta=\gamma\}$ and $\{\eta\ge\gamma\}$ correspond to $\{\tau_D=\tau\}$ and $\{\tau_D\ge\tau\}$;
and the set $\X(\gamma)$ of lattices with exact discrepancy growth $t^\gamma$ corresponds to the set of numbers
with exact approximation order $q^{-\tau}$, studied by Bugeaud \cite{Bug}.

The analogy, however, is far from exact. First, all the parameters $\vartheta_1,\ldots,\vartheta_M$ are determined by
the single lattice $\Lambda$, so we have to control the joint Diophantine properties of the map
$$
\Lambda\mapsto(\vartheta_1,\ldots,\vartheta_M)
$$
on the three-dimensional space $\X$.
Second, the contributions $E_i(\Lambda,t)$ in \eqref{eq:Edecomp} may cancel each other, so the sign and relative size of $E_i(\Lambda,t)$ must be controlled as well.
Both issues require additional, more delicate arguments.
\end{rem}

\subsection*{Organization of the paper}
In Section~\ref{sec:red}, we prove that the discrepancy spectrum is an interval, introduce coordinates on the space $\X$, and express the discrepancy $E(\Lambda,t)$ in terms of
fractional-part sums associated with the sides of the polygon $B$.
In Section~\ref{sec:1d}, we analyze these fractional-part sums using continued fractions and obtain
an exact block formula, an upper bound, and an asymptotic formula on suitable time scales.
In Section~\ref{sec:cf}, we collect the facts from the metric theory of continued fractions that are used later.
In Section~\ref{sec:ae}, we prove Theorem~\ref{thm:ae} by constructing, for almost every lattice, times
at which the discrepancy is large and positive or large and negative, using a Borel--Cantelli argument.
In Section~\ref{sec:hd}, we prove Theorem~\ref{thm:hd}, combining the upper bound with the Jarn\'ik--Besicovitch
theorem and deriving the lower bounds from the Mass Transference Principle.
In Section~\ref{sec:nonotimes}, we prove Proposition~\ref{prop:nonotimes} by an elementary counting argument.

\subsection*{Acknowledgement}
The authors acknowledge the use of Claude Opus 5.5 for proofreading and correcting our initial arguments.
The authors take sole responsibility for any mistakes in this work.

\section{From the polygon to fractional-part sums}\label{sec:red}

We start with a general property of the discrepancy spectrum.

\begin{lem}[Interval property]\label{prop:interval}
For every $\Lambda\in\X$ and every scale function $\phi$ as in Definition~\ref{def:spectrum},
the discrepancy spectrum $\rS_\phi(\Lambda)$ is a closed interval.
\end{lem}

\begin{proof}
Let $F(t):=E(\Lambda,t)/\phi(t)$, $\alpha:=\liminf_{t\to\infty} F(t)$, and $\beta:=\limsup_{t\to\infty} F(t)$. Since the polygon $B$ is closed and contains the origin, the sets $tB$ increase with $t$, so that $\#(\Lambda\cap tB)$ is
nondecreasing and right-continuous in $t$. Since $\vol(tB)$ and $\phi$ are continuous, it follows that
\begin{equation}\label{eq:ccc}
F(t)=\lim_{s\to t^+}F(s)\quad\hbox{and}\quad
F(t)\ge\limsup_{s\to t^-}F(s)\qquad \hbox{for all $t$.}
\end{equation}
Let $c\in(\alpha,\beta)$ and $T>0$. There exist $s>T$ with $F(s)>c$. Let
$$
t_*:=\inf\{t\ge s:\ F(t)\le c\}.
$$
Since $c>\alpha$, this set is nonempty, so that $t_*$ is well-defined.
By \eqref{eq:ccc}, $F>c$ on $[s,s+\e)$ for small $\e>0$, so that $t_*>s$. 
There exists $t_n\to t_*^+$ with $F(t_n)\le c$, and then $F(t_*)\le c$ by \eqref{eq:ccc}.
On the other hand, $F(t)>c$ for all $t\in[s,t_*)$, so that by the second part of \eqref{eq:ccc},
$$
F(t_*)\ \ge\ \limsup_{t\to  t_*^-}F(t)\ \ge\ c.
$$
Hence, $F(t_*)=c$ with $t_*\ge T$. This proves that
$\rS_\phi(\Lambda)=[\alpha,\beta]$.
\end{proof}

We introduce a local coordinate system on $\X$ that will be used
throughout the paper.
Let $\Lambda\in\X$ and let $(v_1,v_2)$ be a basis of $\Lambda$ with $\det(v_1,v_2)=1$. Put
\begin{equation}\label{eq:coords}
	r:=\|v_1\|,
	\qquad
	u:=\frac{v_1}{r},
	\qquad
	\xi:=\langle u,v_2\rangle,
\end{equation}
and let $u^{\perp}$ denote $u$ rotated by $\pi/2$, so that $(u,u^{\perp})$ is a positively oriented
orthonormal frame. Conversely, given $(u,r,\xi)$,
$$
v_1=ru,\quad v_2=\xi\,u+r^{-1}u^{\perp},
$$
and we write $\Lambda(u,r,\xi):=\Z v_1+\Z v_2$ for the corresponding lattice,
so a choice of the basis $(v_1,v_2)$ of $\Lambda$ defines a coordinate system in a neighborhood of $\Lambda$.

We consider a family of lines 
\begin{equation}\label{eq:realline}
	L_s\ :=\ \bigl\{x\in\R^{2}:\ r\,\langle x,u^{\perp}\rangle=s\bigr\}=\R v_1+r^{-1}s\,u^{\perp},
	\qquad s\in\R,
\end{equation}
parallel to $v_1$. Then for $n\in\Z$, $\Lambda\cap L_n=\Z v_1 +nv_2$, so that
\begin{equation}\label{eq:lines}
	\Lambda=\bigsqcup_{n\in\Z}\bigl(\Lambda\cap L_n\bigr).
\end{equation}
Each set $\Lambda\cap L_n$ forms a grid on $L_n$ with spacing $r$. The distance between adjacent lines $L_n$, $n\in \Z$, is $r^{-1}$.

Let $B$ be a closed convex polygon containing the origin in its interior, and let $i=1,\ldots,M$ index its sides. The $i$-th
side has outward unit normal $\nu_i$ and lies on the line $\{x:\langle x,\nu_i\rangle=c_i\}$, where $c_i>0$ since
the origin lies in the interior of $B$.
From now on we assume that no side of $B$ is parallel to the lines $L_n$, that is,
\begin{equation}\label{eq:nondeg0}
	\langle u,\nu_i\rangle\ne0
	\qquad(1\le i\le M).
\end{equation}
Since this excludes only finitely many directions, one 
can always pick a basis of the lattice $\Lambda$ to arrange this.

\begin{lem}\label{lem:genpos}
	For $\Lambda\in\X^{\otimes}$ and $t>0$,
	$\#(\Lambda\cap\partial(tB))\le M.$
\end{lem}

\begin{proof}
	On each of the $M$ lines carrying the sides of $tB$, the points of $\Lambda$ form either the empty set or a coset of $\Lambda\cap\nu_i^\perp$. Hence, for $\Lambda\in\X^{\otimes}$, each of these lines contains at most one point of $\Lambda$.
\end{proof}

\begin{lem}\label{lem:online}
Suppose that $L_n\cap tB=[a_n,b_n]$ with $\langle a_n,u\rangle\le\langle b_n,u\rangle$.
If $a_n\notin\Lambda$, then
\begin{equation}\label{eq:online}
\#\bigl(\Lambda\cap L_n\cap tB\bigr)
\ =\ \frac{|L_n\cap tB|}{r}+\{A_n\}-\{B_n\},
\end{equation}
where
\[
A_n:=\frac{\langle a_n,u\rangle-n\xi}{r},
\qquad
B_n:=\frac{\langle b_n,u\rangle-n\xi}{r} .
\]
If $a_n\in\Lambda$ the right-hand side must be increased by one, and for $\Lambda\in\X^{\otimes}$ this
happens for at most $M$ values of $n$.
\end{lem}

\begin{proof}
We note that $|L_n\cap tB|=\langle b_n,u\rangle-\langle a_n,u\rangle$.	
By \eqref{eq:lines} the relevant points are $nv_2+kv_1$, $k\in\Z$, giving the count
$\#\{k\in\Z:A_n\le k\le B_n\}$. Since for all reals
$A\le B$,
\[
\#\{k\in\Z:\ A<k\le B\}\ =\ \lfloor B\rfloor-\lfloor A\rfloor\ =\ (B-A)+\{A\}-\{B\},
\]
this gives the claim, the endpoint $k=A_n$ being present precisely when $a_n\in\Lambda$. Finally,
those $a_n$ are points of $\Lambda$ on $\partial(tB)$, of which there are at most $M$ by
Lemma~\ref{lem:genpos}.
\end{proof}

Here and later in the paper, we use the function
$\omega(x):=\{x\}-\frac12$.

\begin{lem}\label{lem:riemann}
\[
\sum_{n\in\Z}\frac{|L_n\cap tB|}{r}=\vol(tB)+ R(t)
\qquad\text{with}\qquad
|R(t)|\ \le\ \frac{M}{r^{2}}\,\max_{1\le i\le M}\bigl|\Theta_i(u)\bigr|,
\]
where 
\begin{equation}\label{eq:Theta}
	\Theta_i(u)\ :=\ \frac{\langle u^{\perp},\nu_i\rangle}{\langle u,\nu_i\rangle}.
\end{equation}
\end{lem}

\begin{proof}
Let $\ell(\sigma)=|L_{\sigma r}\cap tB|$, with $L_s$ as in \eqref{eq:realline}. This function is
continuous, compactly supported, and piecewise linear with at most $M$ breakpoints, and
$\int_\R \ell(\sigma)\, d\sigma=\vol(tB)$.
From the identity $\lfloor x\rfloor=x-\{x\}$ one gets
\begin{align*}
r^{-1}\sum_{n\in\Z}|L_n\cap tB|=&
r^{-1}\sum_{n\in \Z}\ell(n r^{-1})
=r^{-1}\int_\R\ell(\sigma)\,d\bigl\lfloor \sigma r\bigr\rfloor\\
=&\int_\R\ell(\sigma)\,d\sigma-r^{-1}\int_\R\ell(\sigma)\,d\bigl\{ \sigma r\bigr\}\\
=&\int_\R\ell(\sigma)\,d\sigma+r^{-1}\int_\R\ell'(\sigma)\,\omega(\sigma r)\,d\sigma.
\end{align*}
Suppose that $\ell$ is linear on intervals $J_k$ with slopes $s_k$; since $\ell$ has at most $M$ breakpoints and vanishes outside a compact interval, at most $M$ of the slopes $s_k$ are nonzero.
Since the function $\sigma\mapsto \omega(\sigma r)$ is $r^{-1}$-periodic with
mean zero and bounded by $1/2$, we get
$$
\left|\int_{J_k}\omega(\sigma r)\,d\sigma\right|\le r^{-1}/2\qquad
\hbox{for all $k$. }
$$
Hence,
$$
|R(t)|\le r^{-2}/2\cdot {\sum}_{k}|s_k|.
$$
Finally, as $\sigma$ increases the endpoint of the chord lying on the $i$-th side moves so that
its inner product with $u$ changes at rate $|\Theta_i(u)|$, so that
$$
|s_k|\le 2\max_{1\le i\le M}\bigl|\Theta_i(u)\bigr|\qquad\hbox{for all $k$,}
$$
which gives the claim.
\end{proof}

For a side $i$ of $B$, we write $v_i^{-},v_i^{+}$ for its endpoints, ordered so that
\begin{equation}\label{eq:t2}
\mu^{+}_i:=r\,\bigl\langle v^{+}_i,u^{\perp}\bigr\rangle> \mu^{-}_i:=r\,\bigl\langle v^{-}_i,u^{\perp}\bigr\rangle,
\end{equation}
which is possible by \eqref{eq:nondeg0}, the $i$-th side not being parallel to the lines $L_n$.
Since $x\mapsto r\,\langle x,u^{\perp}\rangle$ is affine along the side of $tB$ joining $tv^{-}_i$ to
$tv^{+}_i$ and takes there exactly the values between $\mu^{-}_it$ and $\mu^{+}_it$, the set of $n\in\Z$ such that
$L_n$ meets the $i$-th side of $tB$ is
\[
\mathcal N_i(t)\ :=\ \Z\cap [\mu^{-}_i t,\mu^{+}_i t].
\]
We put $\epsilon_i:=+1$ if that side carries the entry point $a_n$ of the chords and
$\epsilon_i:=-1$ if it carries the exit point $b_n$, that is $\epsilon_i=-\sign\langle u,\nu_i\rangle$.
By \eqref{eq:nondeg0} the line $L_n$ meets the line carrying the $i$-th side in exactly one point;
let $y^{(i)}_n$ denote it.

Assume now that $\Lambda\in\X^{\otimes}$. Summing \eqref{eq:online} over the occupied lines and grouping the
endpoints by the side on which they lie, Lemma~\ref{lem:riemann} gives
\begin{equation}\label{eq:e10}
E(\Lambda,t)
\ =\ \sum_{i=1}^{M}\epsilon_i\!\!\sum_{n\in\mathcal N_i(t)}
\omega\Biggl(\frac{\bigl\langle y^{(i)}_n,u\bigr\rangle-n\xi}{r}\Biggr)\ +\ O(1).
\end{equation}
Here the $O(1)$ collects the remainder $R(t)$ of Lemma~\ref{lem:riemann}, the at most $M$ lines
with $a_n\in\Lambda$, the at most $M$ lines through a vertex of $tB$, and the constants $\tfrac12$:
every occupied line carries one entry point and one exit point, so
$\sum_{i=1}^{M}\epsilon_i|\mathcal N_i(t)|=O(1)$.

Now we compute the points $y:=y^{(i)}_n$.
Write $y=b\,u^{\perp}+a\,u$. Then $r\,\langle y,u^{\perp}\rangle=n$ gives $b=n/r$, and
$\langle y,\nu_i\rangle=tc_i$ gives
$b\langle u^{\perp},\nu_i\rangle+a\langle u,\nu_i\rangle=tc_i$, whence
$a=\bigl(tc_i-n\langle u^{\perp},\nu_i\rangle/r\bigr)/\langle u,\nu_i\rangle$.
Therefore,
\[
\bigl\langle y^{(i)}_n,u\bigr\rangle\ =\ -n\,\frac{\Theta_i(u)}{r}+t\,\frac{c_i}{\langle u,\nu_i\rangle},
\]
so that $\bigl(\langle y^{(i)}_n,u\rangle-n\xi\bigr)/r=n\vartheta_i+t\lambda_i$, with $\vartheta_i$ and $\lambda_i$ as in \eqref{eq:t1} below, and \eqref{eq:e10} can be rewritten as
\begin{equation}\label{eq:sawdec}
	E(\Lambda,t)
	\ =\ \sum_{i=1}^{M}\epsilon_i\!\!\sum_{n\in\mathcal N_i(t)}
	\omega\bigl(n\,\vartheta_i+t\,\lambda_i\bigr)\ +\ O(1),
\end{equation}
where
\begin{equation}\label{eq:t1}
\vartheta_i:=-\frac{\xi}{r}-\frac{\Theta_i(u)}{r^2},
\qquad
\lambda_i:=\frac{c_i}{r\,\langle u,\nu_i\rangle} .
\end{equation}
Since $c_i>0$, we have $\lambda_i\ne0$.

\begin{lem}\label{lem:Xotimes}
Let $\Lambda\in\X$ and let $(u,r,\xi)$ be coordinates for $\Lambda$ as in \eqref{eq:coords}
satisfying \eqref{eq:nondeg0}. Then
$$
\Lambda\in\X^{\otimes}\quad\Longleftrightarrow\quad \vartheta_1,\ldots,\vartheta_M\notin\Q .
$$
\end{lem}

\begin{proof}
For $(k_1,k_2)\in\Z^2$, we have
$$
\langle k_1v_1+k_2v_2,\nu_i\rangle=(k_1r+k_2\xi)\langle u,\nu_i\rangle+k_2r^{-1}\langle u^\perp,\nu_i\rangle
=r\langle u,\nu_i\rangle\,(k_1-k_2\vartheta_i).
$$
Since $\langle u,\nu_i\rangle\ne 0$ by \eqref{eq:nondeg0}, this vanishes for some
$(k_1,k_2)\ne(0,0)$ if and only if $\vartheta_i\in\Q$.
\end{proof}

For $\vartheta,\varsigma\in \R$, we define
$$
D_{\vartheta,\varsigma}(N):=
\left\{
\begin{tabular}{ll}
$\sum_{1\le k\le N}\omega(k\vartheta+\varsigma)$ &
for $N> 0$,\\
$-\sum_{N<k\le 0} \omega(k\vartheta+\varsigma)$ &
for $N\le 0$.
\end{tabular} 
\right.
$$
Then
$$
\sum_{N_1<n\le N_2}\omega(n\vartheta+\varsigma)
=D_{\vartheta,\varsigma}(N_2)-D_{\vartheta,\varsigma}(N_1)
\quad \hbox{for all $N_1\le N_2$},
$$
and
\begin{equation}\label{eq:negD}
D_{\vartheta,\varsigma}(-N)\ =\ D_{\vartheta,-\varsigma}(N)+O(1)
\qquad(N\ge0)
\end{equation}
for irrational $\vartheta$. Indeed,
$D_{\vartheta,\varsigma}(-N)=-\sum_{m=0}^{N-1}\omega\bigl(-(m\vartheta-\varsigma)\bigr)$,
and $\omega(-x)=-\omega(x)$ for $x\notin\Z$, while $m\vartheta-\varsigma\in\Z$ for at most one $m$.

We can now state the result of the section, which is the form in which the discrepancy is used
below. This corollary follows from \eqref{eq:sawdec} and the definitions of $\mathcal N_i(t)$ and $D_{\vartheta,\varsigma}$.

\begin{cor}\label{cor:general}
Let $\Lambda\in\X^{\otimes}$, and let $(u,r,\xi)$ be coordinates for $\Lambda$ as in \eqref{eq:coords}
satisfying \eqref{eq:nondeg0}. Then, for all $t>0$,
\begin{equation}\label{eq:general}
E(\Lambda,t)\ =\ \sum_{i=1}^{M}\epsilon_i\,E_i(\Lambda,t)\ +\ O(1),
\end{equation}
where
$$
E_i(\Lambda,t):=
D_{\vartheta_i,\lambda_it}\bigl(\lfloor\mu^{+}_it\rfloor\bigr)
-D_{\vartheta_i,\lambda_it}\bigl(\lfloor\mu^{-}_it\rfloor\bigr),
$$
with $\epsilon_i\in\{\pm1\}$ depending only on $B$ and $u$
and with $\vartheta_i$, $\lambda_i$, $\mu^{\pm}_i$ as in \eqref{eq:t2} and \eqref{eq:t1}. The implied
constant depends only on $B$, $u$ and $r$, and it is uniform for $r$ in compact subsets of $(0,\infty)$.
\end{cor}

If the sides $i$ and $i'$ are parallel, so that $\nu_{i'}=-\nu_i$, then $\Theta_{i'}=\Theta_i$, and \eqref{eq:t1}
gives
\begin{equation}\label{eq:parallel}
\vartheta_{i'}=\vartheta_i,\qquad \lambda_{i'}=-\frac{c_{i'}}{c_i}\,\lambda_i,\qquad \epsilon_{i'}=-\epsilon_i .
\end{equation}

The sides of $B$ fall into $N$ classes $I_1,\ldots,I_N$ of parallel sides, each consisting of one or two
sides. All sides in $I_j$ have the same value of $\Theta_i$ and the same slope $\vartheta_i$, which we denote by
$\Theta_j$ and $\vartheta_j$. Thus, from now on, the index $i$ (or $s$) refers to sides and the index $j$ to classes; in particular,
$\vartheta_1$ denotes the slope of the sides in the class $I_1$. We set 
$$
\zeta_j(u):=\Theta_1(u)-\Theta_j(u).
$$
Then
$$
\vartheta_j=\vartheta_1+\frac{\zeta_j(u)}{r^2},
$$
and $\zeta_j(u)\ne0$ for $2\le j\le N$, since the sides in different classes are not parallel.

Later in our argument, we also need to keep track of the quantities
\begin{equation}\label{eq:Xi}
	\Xi_i\ :=\ \bigl(\mu^{+}_i\bigr)^{2}-\bigl(\mu^{-}_i\bigr)^{2}
	\ =\ r^{2}\Bigl(\bigl\langle v^{+}_i,u^{\perp}\bigr\rangle^{2}
	-\bigl\langle v^{-}_i,u^{\perp}\bigr\rangle^{2}\Bigr), \quad 1\le i\le  M.
\end{equation}
We have 
\begin{equation}\label{eq:nondeg}
\Xi_i\ne 0 	
\quad \Longleftrightarrow\quad 
	\bigl\langle v_i^+- v_i^-,u^{\perp}\bigr\rangle\ne0
	\hbox{ and } \bigl\langle v_i^+ + v_i^-,u^{\perp}\bigr\rangle\ne0.
\end{equation}
The first condition is exactly the nondegeneracy condition \eqref{eq:nondeg0}.

Throughout the paper, we always assume that $\Xi_i\ne 0$ for $1\le i\le M$, that is, both conditions in \eqref{eq:nondeg} hold.
Since this excludes only finitely many directions,
every lattice has a basis satisfying it.

\section{Analyzing fractional-part sums}\label{sec:1d}

For an irrational $\vartheta\in\R$, we write $\vartheta=[a_0;a_1,a_2,\ldots]$ for its continued
fraction expansion with partial quotients $a_n=a_n(\vartheta)$, and $p_n/q_n=p_n(\vartheta)/q_n(\vartheta)$
for its convergents. We also set
$$
\kappa_n(\vartheta):=q_n\|q_n\vartheta\|\in(0,1).
$$
When $\vartheta$ is fixed, we abbreviate $\kappa_n=\kappa_n(\vartheta)$.

\begin{lem}\label{lem:block}
	Let $\vartheta \in \mathbb{R} \setminus \mathbb{Q}$ and $n\ge 0$.
	Then the function
	\[
	g_n(\varsigma) := \sum_{l=1}^{q_n} \omega( l\vartheta + \varsigma ), \qquad \varsigma \in \mathbb{R},
	\]
	satisfies
	\begin{equation}\label{eq:gform}
		g_n(\varsigma) = \omega(q_n\varsigma) + \iota_n(q_n\varsigma) + \frac{(-1)^n \kappa_n(\vartheta) (1 + q_n^{-1})}{2}
		=\omega(q_n\varsigma) + \iota_n(q_n\varsigma) + O(\kappa_n(\vartheta)),
	\end{equation}
	where $\iota_n:\R\to\{-1,0,1\}$ is a $1$-periodic function with
	\begin{equation}\label{eq:wzero}
		\iota_n(x) = 0 \qquad \text{when} \qquad \kappa_n(\vartheta) \le \{x\} < 1 - \kappa_n(\vartheta),
	\end{equation}
	and $\iota_n$ has at most one jump in each period.
\end{lem}

\begin{proof}
	Write $q_n \vartheta = p_n + (-1)^n \|q_n \vartheta\|$ and set $K := \lfloor q_n \varsigma \rfloor \in \mathbb{Z}$, so that $q_n \varsigma = K + \{q_n\varsigma\}$. For each $1 \le l \le q_n$, we decompose the phase as
	\[
	l\vartheta + \varsigma 
	= \frac{l p_n + K + \upsilon_l + \{q_n\varsigma\}}{q_n},
	\qquad 
	\upsilon_l := l (-1)^n \|q_n \vartheta\|,
	\]
	where 
	\begin{equation}\label{eq:vl}
	|\upsilon_l| \le q_n \|q_n \vartheta\| = \kappa_n \le 1.
	\end{equation}
	Since $\gcd(p_n, q_n) = 1$, as $l$ ranges over $\{1, \dots, q_n\}$, the residue classes $s_l := (l p_n + K) \bmod q_n$
	run bijectively over $\{0, 1, \dots, q_n - 1\}$, and 
	\[
	g_n(\varsigma)=
	\sum_{l=1}^{q_n} \omega\Bigl( 
	\frac{s_l + \upsilon_l + \{q_n\varsigma\}}{q_n} \Bigr).
	\]
	Since the values of the numerator are in $(-1, q_n + 1)$, 
	\[
	\Bigl\{ \frac{s_l + \upsilon_l + \{q_n\varsigma\}}{q_n} \Bigr\} 
	= \frac{s_l + \upsilon_l + \{q_n\varsigma\}}{q_n} + \varepsilon_l\big(\{q_n\varsigma\}\big),
	\]
	where 
	$$
	\varepsilon_l(x):=
	\left\{
	\begin{tabular}{ll}
	$1$ & if $s_l = 0$ and $\upsilon_l + x < 0$,\\
	$-1$ & if $s_l = q_n - 1$ and $\upsilon_l + x \ge 1$,\\
	$0$ & otherwise
	\end{tabular}
	\right.
	$$
	and
	$$
	g_n(\varsigma) = \sum_{l=1}^{q_n} \Bigl( \frac{s_l + \upsilon_l + \{q_n\varsigma\}}{q_n} - \frac{1}{2} \Bigr) + \iota_n(q_n\varsigma)
	$$
	with the $1$-periodic function $\iota_n(x) := \sum_{l=1}^{q_n} \varepsilon_l(\{x\})$.
	We note that $\varepsilon_l=1$ and $\varepsilon_l=-1$ can occur at most once, so that $\iota_n \in \{-1, 0, 1\}$.
	To get a more explicit formula for $0\le x<1$, let us suppose that $s_{l_1}=0$ and $s_{l_2}=q_n-1$. Then, when $n$ is even,
	all $\upsilon_l$ are positive, and 
	$$
	\iota_n(x) =       \begin{cases}       0 & \text{if } 0 \le x < 1 - \upsilon_{l_2}, \\      -1 & \text{if } 1 - \upsilon_{l_2} \le x < 1.      \end{cases}
	$$
	Similarly, when $n$ is odd, all $\upsilon_l$ are negative, and 
	$$
	\iota_n(x) =       \begin{cases}       1 & \text{if } 0 \le x < -\upsilon_{l_1}, \\      0 & \text{if } -\upsilon_{l_1} \le x < 1.      \end{cases}
	$$
	This verifies the properties of $\iota_n$.
	Finally, we obtain
	\begin{align*}
		g_n(\varsigma) 
		&= \frac{1}{q_n} \sum_{s=0}^{q_n - 1} s + \frac{1}{q_n} \sum_{l=1}^{q_n} \upsilon_l + \{q_n\varsigma\} - \frac{q_n}{2} + \iota_n(q_n\varsigma) \\
		&= \frac{q_n - 1}{2} + \frac{(-1)^n \|q_n\vartheta\| (q_n + 1)}{2} + \{q_n\varsigma\} - \frac{q_n}{2} + \iota_n(q_n\varsigma) \\
		&= \omega(q_n\varsigma) + \iota_n(q_n\varsigma) + \frac{(-1)^n \kappa_n (1 + q_n^{-1})}{2},
	\end{align*}
	which yields~\eqref{eq:gform}.
\end{proof}

For irrational $\vartheta$ with convergents $p_k/q_k$ and partial quotients $a_k$ and $Q\ge 1$, we choose the index $K$ such that $q_K\le Q<q_{K+1}$ and define
$$
\Gamma_{Q}(\vartheta):=\sum_{k<K}a_{k+1}+\frac{Q}{q_K}.
$$
Note that since $q_{k+1}/q_k< a_{k+1}+1$, 
$$
\Gamma_{Q}(\vartheta)\ \le  \sum_{k=0}^{K}a_{k+1} +1.
$$

\begin{lem}\label{lem:1dupper}
	Let $\vartheta$ be irrational with convergents $p_k/q_k$ and partial quotients $a_k$, and let $\varsigma\in\R$. Let $Q \ge 1$. Then for every interval
$\mathcal N\subset[1,Q]\cap\Z$,
\begin{equation}\label{eq:1dupper}
	\Bigl|\sum_{n\in\mathcal N}\omega( n\vartheta + \varsigma )\Bigr|
	\ \ll\ \Gamma_{Q}(\vartheta)
\end{equation}
with an absolute constant.
\end{lem}

\begin{proof}
	Writing an arbitrary interval as $\mathcal{N} = [1, N_2] \setminus [1, N_1 - 1]$ with $1 \le N_1 \le N_2 \le Q$, it suffices to treat $\mathcal{N} = \{1, \dots, N\}$ with $N \le Q$.
	Every integer $N \in [1, q_{K+1})$ admits an Ostrowski expansion
	\[
	N = \sum_{k=0}^{K} b_k q_k,\quad\hbox{ with }
	0 \le b_0 < a_1,\;\; 0 \le b_k \le a_{k+1}\hbox{ for $k < K$},\;\; b_K = \lfloor N / q_K \rfloor.
	\]
	This expansion induces a partition of the index set $\{1, \dots, N\}$ into $\sum_{k=0}^K b_k$ consecutive blocks,
	and each such block contributes the sum
	\[
	\sum_{l=1}^{q_k} \omega\bigl( (c + l)\vartheta + \varsigma \bigr)
	= g_k(\varsigma + c\vartheta),
	\]
	where $g_k$ is defined in Lemma~\ref{lem:block}. By that lemma,
	$|g_k|=O(1)$ with a uniform constant. Thus,
	\[
	\Biggl|\sum_{n=1}^N \omega( n\vartheta + \varsigma ) \Biggr|
	\ll \sum_{k=0}^K b_k
	\;\le\; \sum_{k < K} a_{k+1} + \lfloor N / q_K \rfloor.
	\]
\end{proof}

Lemma~\ref{lem:1dupper} is no surprise: the homogeneous version of these formulas appeared in
Hardy--Littlewood~\cite{hl1,hl2}, such sums were also studied by Hecke~\cite{hecke} and Khinchin~\cite{Khi}, and Ostrowski~\cite{ost}
developed his expansion precisely for estimating such sums. Moreover, the bound $|g_k|=O(1)$ is a particular
case of the Denjoy--Koksma inequality. We have included the proof of Lemma~\ref{lem:1dupper} for completeness.
We note that an upper bound alone is not sufficient for our purposes: the exact formula of
Lemma~\ref{lem:block} is crucial for the subsequent argument.

Combining Lemma~\ref{lem:1dupper} with Corollary~\ref{cor:general}, we obtain the following explicit upper bound
for the discrepancy, which is of the same type as \cite[Th.~1]{Skr93} for polygons in general position. Recall that the sides in the class $I_j$ of
parallel sides have the same slope $\vartheta_j$.

\begin{lem}\label{lem:Eupper}
Let $\Lambda\in\X^{\otimes}$, and let $(u,r,\xi)$ be coordinates for $\Lambda$ as in \eqref{eq:coords} satisfying
\eqref{eq:nondeg0}. Put $\bar\mu:=\max_s\max(|\mu_s^-|,|\mu_s^+|)$, where the maximum is over all sides $s$ of $B$.
Then for all $t\ge1$,
$$
|E(\Lambda,t)|\ \ll\ 1+\sum_{j=1}^N\Gamma_{\bar\mu t+1}(\vartheta_j),
$$
where the implied constant depends only on $B$, $u$ and $r$.
\end{lem}

\begin{proof}
By Corollary~\ref{cor:general}, $E(\Lambda,t)=\sum_s\epsilon_sE_s(\Lambda,t)+O(1)$, where $E_s(\Lambda,t)$ is the
difference of the values of $D_{\vartheta_s,\lambda_st}$ at $\lfloor\mu^+_st\rfloor$ and at
$\lfloor\mu^-_st\rfloor$. Both arguments have absolute value at most $Q:=\bar\mu t+1$. For a positive argument
$N$, $D_{\vartheta_s,\lambda_st}(N)$ is a sum over the interval $[1,N]\subset[1,Q]$, so Lemma~\ref{lem:1dupper}
bounds it by $O\bigl(\Gamma_{Q}(\vartheta_s)\bigr)$. For a nonpositive argument, we first apply \eqref{eq:negD}.
\end{proof}

\begin{cor}\label{cor:centred}
	Let $\vartheta$ be irrational with convergents $p_n/q_n$, and let $\varsigma\in\R$.
	Suppose that
	\begin{equation}\label{eq:cond}
	\kappa_n(\vartheta)\le\tfrac18\qquad\hbox{and}\qquad |\omega(q_n\varsigma)|\le\tfrac14 .
	\end{equation}
	Then for every $0 \le N \le (8\|q_n\vartheta\|)^{-1}$,
	\[
	D_{\vartheta,\varsigma}(N)
	= \omega(q_n\varsigma)\,\bigl\lfloor {N}/{q_n}\bigr\rfloor+\frac{(-1)^{n}\kappa_n(\vartheta)}{2}\bigl\lfloor {N}/{q_n}\bigr\rfloor^{2}
	+ O\bigl(\Sigma_{n}(\vartheta)\bigr),
	\]
	where
	$$
	\Sigma_{n}(\vartheta):=\sum_{k< n} a_{k+1}.
	$$
	In particular, if additionally $|\omega(q_n\varsigma)|\le\kappa_n(\vartheta)$, then for every
	$0 \le N \le (8\|q_n\vartheta\|)^{-1}$,
	\begin{equation}\label{eq:centred}
	D_{\vartheta,\varsigma}(N)
	= \frac{(-1)^{n}\kappa_n(\vartheta)}{2}\bigl\lfloor {N}/{q_n}\bigr\rfloor^{2}
	+ O\bigl(\Sigma_{n}(\vartheta)\bigr).
	\end{equation}
	The implied constants are absolute.
\end{cor}

\begin{proof}
	Let $m = \lfloor N/q_n \rfloor\le (8\kappa_n)^{-1}$.
	First, we establish a formula for $D_{\vartheta,\varsigma}(m q_n)$.
	Writing the summation index as $k=iq_n+l$ with $0\le i<m$ and $1\le l\le q_n$, we have
	$$
	k\vartheta\equiv l\vartheta+i(-1)^n\|q_n\vartheta\|\pmod 1,
	$$
	and hence, with the notation of Lemma~\ref{lem:block},
	\begin{equation}\label{eq:blocks}
		D_{\vartheta,\varsigma}(m q_n) = \sum_{i=0}^{m-1} g_n\bigl(\varsigma + i (-1)^n \|q_n\vartheta\|\bigr).
	\end{equation}
	Next, we use \eqref{eq:gform}. The answer is expressed in terms of
	$$
	\beta_i:=\{q_n\varsigma+i(-1)^{n}\kappa_n\},\qquad 0\le i<m.
	$$
	Since $i\kappa_n\le\tfrac18$ and $|\omega(q_n\varsigma)|\le\tfrac14$,
	we have $\beta_i=\tfrac12+\omega(q_n\varsigma)+i(-1)^n\kappa_n\in[\tfrac18,\tfrac78]\subset[\kappa_n,1-\kappa_n]$, so that the
	$\iota_n$-term in \eqref{eq:gform} vanishes by \eqref{eq:wzero}, and
	\[
		g_n\bigl(\varsigma+i(-1)^{n}\|q_n\vartheta\|\bigr)
		= \omega(q_n\varsigma)+i(-1)^{n}\kappa_n+O(\kappa_n).
	\]
	Therefore, \eqref{eq:blocks} gives
	\[
	D_{\vartheta,\varsigma}(mq_n)
	= \omega(q_n\varsigma)\,m+(-1)^{n}\kappa_n\frac{m(m-1)}{2} + O(m\kappa_n)
	= \omega(q_n\varsigma)\,m+\frac{(-1)^{n}\kappa_n}{2}m^{2} + O(1).
	\]
	It remains to estimate the sum
	$$
	\sum_{mq_n+1\le k\le N}\omega(k\vartheta+\varsigma)
	=D_{\vartheta,\varsigma+mq_n\vartheta}(N-mq_n),
	$$
	and Lemma~\ref{lem:1dupper} with $Q=q_n$ gives the bound $O\bigl(\Sigma_{n}(\vartheta)\bigr)$.
	Finally, \eqref{eq:centred} follows since
	$\lfloor N/q_n \rfloor\ll \kappa_n^{-1}$.
\end{proof}

\begin{cor}\label{lem:quadratic}
	Let $\vartheta\in\R\backslash\Q$ with convergents $p_n/q_n$ such that
	$\kappa_n(\vartheta)\le\tfrac18$, and let $\mu^{-}<\mu^{+}$ and $\lambda\in\R$. Define
	\[
	S(t) := D_{\vartheta,\lambda t}\bigl(\lfloor\mu^{+}t\rfloor\bigr)
	- D_{\vartheta,\lambda t}\bigl(\lfloor\mu^{-}t\rfloor\bigr).
	\]
	Then for every $t>0$ satisfying
	$$
	|\omega(q_n\lambda t)|\le\tfrac14\qquad\hbox{and}\qquad
	|\mu^{\pm}|\,t \le (8\|q_n\vartheta\|)^{-1},
	$$
	we have
	\begin{equation}\label{eq:quadratic}
		S(t) = \omega(q_n\lambda t)\,\frac{(\mu^{+}-\mu^{-})\,t}{q_n}+\frac{(-1)^{n}\kappa_n(\vartheta)\bigl((\mu^{+})^{2}-(\mu^{-})^{2}\bigr)}{2\,q_n^{2}}\;t^{2}
		+ O\bigl(\Sigma_{n}(\vartheta)\bigr).
	\end{equation}
	In particular, if additionally $|\omega(q_n\lambda t)|\le\kappa_n(\vartheta)$, then
	\begin{equation}\label{eq:centred2}
		S(t) = \frac{(-1)^{n}\kappa_n(\vartheta)\bigl((\mu^{+})^{2}-(\mu^{-})^{2}\bigr)}{2\,q_n^{2}}\;t^{2}
		+ O\bigl(\Sigma_{n}(\vartheta)\bigr).
	\end{equation}
	The implied constants are absolute.
\end{cor}

\begin{proof}
	We will show that for $\mu=\mu^\pm$,
	\begin{equation}\label{eq:Dmu}
	D_{\vartheta,\lambda t}\bigl(\lfloor\mu t\rfloor\bigr)= \omega(q_n\lambda t)\,\frac{\mu t}{q_n}+\frac{(-1)^n\kappa_n}{2}\,\frac{\mu^2t^2}{q_n^2}+O\bigl(\Sigma_n(\vartheta)\bigr),
	\end{equation}
	which gives \eqref{eq:quadratic}. 
	Then \eqref{eq:centred2} also follows from our assumptions.
	When $\mu\ge0$, we apply Corollary~\ref{cor:centred} with $N=\lfloor\mu t\rfloor$.
	When $\mu<0$, we use \eqref{eq:negD} to get 
	$$
	D_{\vartheta,\lambda t}\bigl(\lfloor\mu t\rfloor\bigr)=
	D_{\vartheta,\lambda t}\bigl(-\lfloor|\mu| t\rfloor\bigr)+O(1)=
	D_{\vartheta,-\lambda t}\bigl(\lfloor|\mu| t\rfloor\bigr)+O(1)
	$$
	and also apply Corollary~\ref{cor:centred}.
	Note that $\omega(-q_n\lambda t)=-\omega(q_n\lambda t)$, since
$q_n\lambda t\notin\Z$ because of our assumptions. 
	Let $m:=\bigl\lfloor {\lfloor|\mu|t\rfloor}/{q_n}\bigr\rfloor$.
	In both cases, we obtain
	\[
	D_{\vartheta,\lambda t}\bigl(\lfloor\mu t\rfloor\bigr)
	= \hbox{sign}(\mu)\,\omega(q_n\lambda t)\,m+\frac{(-1)^{n}\kappa_n}{2}\,m^{2}
	+ O\bigl(\Sigma_{n}(\vartheta)\bigr).
	\]
	Finally, 
	$$
	m=|\mu|t/q_n+O(1)\quad\hbox{and}\quad
	m^2 =\mu^2t^2/q_n^{2}+O\bigl(|\mu|t/q_n\bigr)
	=\mu^2t^2/q_n^{2}+O(\kappa_n^{-1}),
	$$
	which gives \eqref{eq:Dmu}.
\end{proof}


\section{Metric theory of continued fractions}\label{sec:cf}

For irrational $z\in\R$ we use the partial quotients $a_k(z)$ and the convergents $p_k(z)/q_k(z)$
as in Section~\ref{sec:1d}; for $k\ge1$ they depend only on $z$ mod $1$.
Throughout the paper, we use the following standard facts (see \cite[Ch.~I]{Khbook}): for $k\ge1$,
\begin{align}
a_{k+1}q_k\ \le&\ q_{k+1}\ \le\ (a_{k+1}+1)\,q_k, \tag{CF1}\label{CF1}\\
q_k\ \ge&\ 2^{(k-1)/2}, \tag{CF2}\label{CF2}\\
\frac{1}{q_{k+1}+q_k}\ <&\ \|q_kz\|=|q_kz-p_k|\ <\ \frac{1}{q_{k+1}}. \tag{CF3}\label{CF3}
\end{align}
We also use the following results.

\begin{prop}\label{p:cont}
\begin{enumerate}	
\item[(a)] (Khinchin--L\'evy, \cite[Theorem~31, p.~65]{Khbook})
There exists $H \ge 1$ such that for almost all $z\in\R$,
$$
\log q_m(z)\ \le\ Hm\qquad\hbox{for all sufficiently large $m$.}
$$
\item[(b)] (\cite[Cor.~1]{DV}) For almost all $z\in\R$,
$$
\sum_{k=1}^{m}a_k(z)\ \le\ {2}({\log 2})^{-1}\,m\log m+\max_{1\le k\le m}a_k(z)\quad\hbox{for all sufficiently large $m$.}
$$
\item[(c)] (\cite[Cor.~2]{DV}) For almost all $z\in\R$,
$$
\sum_{k=1}^{m}a_k(z)\ =\ O_{z,\e}\Bigl(m\,(\log m)^{1+\e}\Bigr)\qquad\hbox{for every $\e>0$}.
$$
\item[(d)] (Borel--Bernstein, \cite[Theorem~30, p.~63]{Khbook}) Let $\varrho:\N\to(0,\infty)$. 
\begin{itemize}	
\item If $\sum_{n}\varrho(n)^{-1}=\infty$, then for almost all $z\in\R$,
$$
a_n(z)>\varrho(n)\qquad\hbox{for infinitely many $n$.}
$$
\item If $\sum_{n}\varrho(n)^{-1}<\infty$, then for almost all $z\in\R$,
$$
a_n(z)\le\varrho(n)\qquad\hbox{for all sufficiently large $n$.}
$$
\end{itemize}

\end{enumerate}
\end{prop}

For irrational $\vartheta\in\R$ and $k\ge0$ write
\begin{equation}\label{eq:cylinder}
	\rC_k(\vartheta)\ :=\ \bigl\{z\in\R\sm\Q:\ a_i(z)=a_i(\vartheta)\ \text{ for }0\le i\le k\bigr\}
\end{equation}
for the \emph{cylinder of level $k$} through $\vartheta$.
It can be computed in terms of convergents $p_k/q_k$ of $\vartheta$: $\rC_k(\vartheta)$ consists of the irrational points of the open interval with endpoints $\frac{p_k}{q_k}$ and $\frac{p_k+p_{k-1}}{q_k+q_{k-1}}$,
so that $\rC_k(\vartheta)$ is essentially 
an interval of size $\frac{1}{q_k(q_k+q_{k-1})}\asymp q_k^{-2}$.

\begin{lem}\label{lem:cyl}
For every bounded interval $J\subset\R$, $n>m\ge 0$ and $s,s'\ge1$,
\begin{align*}
&\bigl(|J|-O(2^{-n})\bigr) s^{-1} \ll  \bigl|\{z\in J:\, a_{n+1}(z)>s\}\bigr|\ \ll
\bigl(|J|+O(2^{-n})\bigr) s^{-1},
\end{align*}
and
\begin{align*}
&\bigl|\{z\in J:\, a_{n+1}(z)>s,\, a_{m+1}(z)>s'\}\bigr| \ll
\bigl(|J|+O(2^{-m})\bigr) (s\, s')^{-1}
\end{align*}
with absolute constants.
\end{lem}

\begin{proof}
The cylinders $\rC_n$
partition $\R\sm\Q$ and have  size $\asymp q_n^{-2}\le 2^{1-n}$, by \eqref{CF2}.
Therefore, we can pick intervals $J^-\subset J\subset J^+$
which are unions of the cylinders $\rC_n$ 
such that 
\begin{equation}\label{eq:J}
|J^\pm|=|J|\pm O(2^{-n}).
\end{equation}
For each cylinder $\rC_n$ and every $r\ge 1$, we use the bound
\cite[Sect.~12, p.~60]{Khbook}:
$$
\bigl|\{z\in \rC_n:\,a_{n+1}(z)=r\}\bigr|\asymp |\rC_n|\, r^{-2}
$$
with absolute constants.
Summing over $r>s$, we get
\begin{equation}\label{eq:cylfrac}
\bigl|\{z\in \rC_n:\,a_{n+1}(z)>s\}\bigr|\asymp |\rC_n|\, s^{-1}.
\end{equation}
Since $J^\pm$ are unions of the cylinders, this bound also holds for them.
To deal with general intervals $J$, we use \eqref{eq:J} and derive 
the first estimate.

To prove the second bound, we now pick $J^+\supset J$ which is a union of the cylinders $\rC_m$ with
$|J^+|=|J|+O(2^{-m})$. Since $m<n$, the set $J^+\cap \{a_{m+1}>s'\}$
is a union of cylinders $\rC_{m+1}$, and hence of cylinders $\rC_n$, so that it follows from \eqref{eq:cylfrac} that 
$$
\begin{aligned}
\bigl|\{z\in J:\, a_{n+1}(z)>s,\, a_{m+1}(z)>s'\}\bigr|
&\ \le\ \bigl|\{z\in J^+:\, a_{n+1}(z)>s,\, a_{m+1}(z)>s'\}\bigr|\\
&\asymp |J^+\cap \{a_{m+1}>s'\}|\, s^{-1}.
\end{aligned}
$$
Applying \eqref{eq:cylfrac} with $m$ in place of $n$ to the cylinders $\rC_m$ forming $J^+$, we get
$$
|J^+\cap \{a_{m+1}>s'\}|\asymp|J^+|\,s'^{-1},
$$
which gives the second bound.
\end{proof}

We recall a well-known characterization of the set $\rJ(\tau)$ defined in \eqref{eq:w1} in terms of continued fraction expansions. Since a version of this argument will also be used later, we include its proof.

\begin{lem}\label{l:well}
Let $\tau>1$. For irrational $z$, $z\in \rJ(\tau)$ when $a_{n+1}(z)\ge q_n(z)^{\tau-1}$ for infinitely many $n$, and conversely, 
$z\in \rJ(\tau)$ implies that 
$a_{n+1}(z)\ge q_n(z)^{\tau-1}-2$ for infinitely many $n$.
\end{lem}

\begin{proof}
By \eqref{CF1} and \eqref{CF3},
$$
\frac{1}{(a_{n+1}+2)q_n}<\|q_nz\|<\frac{1}{a_{n+1}q_n},
$$
which directly implies one of the claims. Conversely,
suppose that $\|qz\|<q^{-\tau}$ for infinitely many $q$. Let $p$ be the integer with $|qz-p|=\|qz\|$, and write
$p/q=p_*/q_*$ in lowest terms, $q=dq_*$. Then
$$
|q_*z-p_*|=\frac{\|qz\|}{d}<q^{-\tau}\le q_*^{-\tau}.
$$
Since $z$ is irrational, $q_*\to\infty$ along these $q$, so that
$$
\Bigl|z-\frac{p_*}{q_*}\Bigr|<q_*^{-(1+\tau)}<\frac{1}{2q_*^2}\qquad\hbox{for large $q_*$.}
$$
By Legendre's theorem \cite[Theorem~19]{Khbook}, $p_*/q_*=p_n/q_n$ is a convergent of $z$, and
$\|q_nz\|< q_n^{-\tau}$. This holds for infinitely many $n$, and, by the above bound, implies
that $a_{n+1}\ge q_n^{\tau-1}-2$ for these $n$'s.
\end{proof}

We also need a bound for the quantity $\Gamma_Q(z)$ defined in Section~\ref{sec:1d}. Let
\begin{equation}\label{eq:D}
\rD:=\{ 
z\in\R\backslash \Q:\, 
\Gamma_Q(z)\le(\log Q)^2\quad\hbox{for all sufficiently large
$Q$}
\}.
\end{equation}

\begin{lem}\label{lem:generic}
The set $\rD$ has full measure in $\R$.
\end{lem}

\begin{proof}
By \eqref{CF2}, we have $K\le1+2\log_2Q$, and the claim follows from Proposition~\ref{p:cont}(c) and the bound for $\Gamma_Q$ in Section~\ref{sec:1d}.
\end{proof}

\begin{rem}\label{rem:generic}
Proposition~\ref{p:cont}(c) gives a better bound: 
for almost all $z$,
$$
\Gamma_Q(z)\ =\ O_{z,\e}\bigl(\log Q\,(\log\log Q)^{1+\e}\bigr)\qquad\hbox{for every $\e>0$}.
$$
However, the set $\rD$ is already sufficient for our argument.
\end{rem}

\begin{lem}\label{lem:Dnotapprox}
	For $\tau>1$, $\rD\cap \rJ(\tau)=\emptyset$.
\end{lem}

\begin{proof}
For $z\in \rD$, we have $a_{n+1}\le \Gamma_{q_{n+1}}(z)\le (\log q_{n+1})^2$ for sufficiently large $n$. By \eqref{CF1}, $\log q_{n+1}\le\log q_n+\log(a_{n+1}+1)$, and this gives $a_{n+1}=O\bigl((\log q_n)^2\bigr)$. This is incompatible with the characterization of the set 
$\rJ(\tau)$ given by Lemma~\ref{l:well}, because $q_n^{\tau-1}-2$ grows faster than $(\log q_n)^2$.
\end{proof}

\section{Generic lattices}\label{sec:ae}

\subsection{Construction of lattices with large discrepancy}
Throughout the argument we use the coordinate system 
$(u,r,\xi)$ defined by \eqref{eq:coords} chosen 
so that $u$ belongs to the set $U$ of unit vectors $u$ with $\Xi_i\ne0$ for all $i$ (see \eqref{eq:nondeg}); the complement of $U$ is finite.
Note that the sign of $\Xi_i$ depends only on $u$. We use the notation of Section~\ref{sec:red}, in particular Corollary~\ref{cor:general} and the classes $I_j$ of parallel sides.
It is sufficient to prove that for almost all $(u,r,\xi)$,
the lattices $\Lambda(u,r,\xi)$ satisfy the claim.
Furthermore, by Fubini's theorem it suffices to prove Theorem~\ref{thm:ae} for $\Lambda(u,r,\xi)$
with $u\in U$ fixed and almost all $(r,\xi)$.
We fix $u$ and use a new coordinate system  with $\xi$ replaced by 
$$
x:=\vartheta_1=-\xi/r-\Theta_1(u)/r^2.
$$
For fixed $r$ this is an
affine bijection in $\xi$, so $(r,\xi)\mapsto(r,x)$ is a diffeomorphism of $(0,\infty)\times\R$. Then
$$
\vartheta_1=x,\qquad \vartheta_j=x+w_j(r),\quad w_j(r):=\zeta_j(u)\,r^{-2}\quad(2\le j\le N).
$$
Since $\zeta_j(u)\ne0$,
we have $w_j'(r)=-2\zeta_j(u)r^{-3}\ne0$. 
It suffices to consider $(r,x)$ in a compact square $Q_0\subset(0,\infty)\times\R$. Throughout the rest
of the section, implied constants depend only on $B$, $u$, $\psi$ and $Q_0$, unless stated otherwise.
Let $Q_1$ be the set of $(r,x)\in Q_0$ such that $x$ and $\vartheta_j=x+w_j(r)$, $2\le j\le N$, are irrational
and satisfy the conclusions of Proposition~\ref{p:cont}(a)--(b).  Note that $Q_1$ has full measure
in $Q_0$ by Fubini's theorem. By Lemma~\ref{lem:Xotimes}, $\Lambda\in\X^{\otimes}$ for $(r,x)\in Q_1$,
and by \eqref{eq:general},
\begin{equation}\label{eq:sss}
E(\Lambda,t)=\sum_{j=1}^N\sum_{i\in I_j}\epsilon_iE_i(\Lambda,t)+O(1),
\end{equation}
where $\epsilon_i$ depend only on $u$, and all sides $i\in I_j$ have the slope $\vartheta_j$.
A danger is that the contributions of different classes $I_j$ in \eqref{eq:sss} may cancel out.
To exclude this possibility we choose the coordinates so that 
one of the terms $E_i(\Lambda,t)$ is significantly larger,
which will be guaranteed by the choice of the sets $G_n$ introduced below.

Examining the formula \eqref{eq:quadratic}, we note that one has to control $\omega(q_n\lambda\, t)$ as $t$ varies. In fact, more generally 
we will have to control 
the pairs $\bigl(\omega(q_n\lambda_{i}\, t),\omega(q_n\lambda_{i'}\, t)\bigr)$ for two parallel sides $i$ and $i'$.
To analyze this problem, we fix
$\rho>0$ and consider the linear flow $t\mapsto(t,\rho t)$ mod $\Z^2$ on the torus $\mathbb{T}^2=\R^2/\Z^2$, written
in coordinates centered at $(\frac12,\frac12)$:
$$
\Omega(t)=\bigl(\Omega_1(t),\Omega_2(t)\bigr):=\bigl(\omega(t),\,\omega(\rho t)\bigr)\in\bigl[-\tfrac12,\tfrac12\bigr)^2,
\qquad t\in\R.
$$

\begin{lem}\label{lem:kron}
Let $\rho>0$. There exist $\delta=\delta(\rho)\in(0,\frac14]$ and $L=L(\rho)>0$ such that every interval of length $L$
contains a number $t$ with
$$
0\le\Omega_1(t),\Omega_2(t)\le\tfrac14\qquad \hbox{and}\qquad \max\bigl(\Omega_1(t),\Omega_2(t)\bigr)\ge\delta.
$$
Similarly, every interval of length $L$ contains a number $t$ with
$$
-\tfrac14\le\Omega_1(t),\Omega_2(t)\le0\qquad \hbox{and}\qquad \min\bigl(\Omega_1(t),\Omega_2(t)\bigr)\le-\delta.
$$
\end{lem}

\begin{proof}
Suppose that $\rho$ is irrational. The flow $z\mapsto z +(t,\rho t)\pmod {\Z^2}$ is minimal
on the torus $\mathbb{T}^2$. Moreover,
the times at which an orbit visits a given nonempty
open set have bounded gaps (see, for example, \cite[Chapter~1]{Fu}).
This implies our claim because the corresponding set has nonempty interior for small $\delta>0$.

Suppose that $\rho=p/q\in\Q$ with coprime $p,q\in\N$.
The orbits of the flow are periodic with period $q$, so
$L=q$, and it is sufficient to show existence of one $t$. 

We first show that a point $y=(y_1,y_2)\in[-\frac12,\frac12)^2$ lies on the orbit, that is, $y=\Omega(t)$ for some $t$, if and only if
\begin{equation}\label{eq:orbit}
p\,y_1-q\,y_2\equiv\tfrac{q-p}2\pmod 1 .
\end{equation}
Indeed, if $y=\Omega(t)$, then $y_1\equiv t-\frac12\pmod1$ and $y_2\equiv\rho t-\frac12\pmod1$, which implies \eqref{eq:orbit}. Conversely, suppose that \eqref{eq:orbit} holds, so that
$p\,y_1-q\,y_2 = \tfrac{q-p}2+l$ with $l\in\Z$.
Since $p$ and $q$ are coprime, there is $k\in\Z$ with $pk\equiv-l\pmod q$. Let $t:=y_1+\frac12+k$.
Since $y_1+\frac12\in[0,1)$, we have $\Omega_1(t)=y_1$. Moreover, $q(y_2+\frac12)=p(y_1+\frac12)-l$, so that
$$
\rho t=\frac{p(y_1+\frac12)+pk}{q}=y_2+\tfrac12+\frac{l+pk}{q}\equiv y_2+\tfrac12\pmod 1,
$$
and hence $\Omega_2(t)=y_2$, since $y_2+\frac12\in[0,1)$. Thus $\Omega(t)=y$.

When $q-p$ is even, $y:=\bigl(qs,ps\bigr)$ satisfies
\eqref{eq:orbit} for any $s$. Taking 
$s:=(4\max(p,q))^{-1}$, we get $0<y_1,y_2\le \tfrac14$ and $\max(y_1,y_2)=\tfrac14$, so the claim holds with $\delta=\frac14$.

Suppose that $q-p$ is odd. Then $p\ge2$ or $q\ge2$. When $p\ge 2$, $y:=\bigl(\tfrac{1}{2p},0\bigr)$ gives 
a solution of \eqref{eq:orbit}, and the result holds with $\delta=\tfrac{1}{2p}$. When $q\ge 2$, the point $y:=\bigl(0,\tfrac1{2q}\bigr)$ satisfies \eqref{eq:orbit}, and the result holds with $\delta=\tfrac1{2q}$.
This exhausts all possibilities and proves the lemma for the first set of inequalities. The second set of inequalities follows by applying the symmetry $y\mapsto-y$ to the points $y$ constructed above, since it preserves \eqref{eq:orbit}.
\end{proof}

	Let $\psi:[1,\infty)\to(0,\infty)$ be nondecreasing and satisfy \begin{equation}\label{eq:psi0}
		\psi(2x)=O(\psi(x))\quad\hbox{and}\quad	
		\psi(x)\ge\log x\qquad \hbox{for all sufficiently large $x$}. 
	\end{equation}
	We also assume that the series \eqref{eq:psisum} diverges, that is, $\sum_{n\ge 1} (n\psi(n))^{-1}=\infty$.
	The second assumption in \eqref{eq:psi0} is not restrictive: it is removed in Section~\ref{sec:ae-proof}.
	We put
	$$
	f(n):=n\,\psi(n),
	$$
	so that $f$ is nondecreasing and satisfies
	\begin{equation}\label{eq:f}
		\sum_{n\ge 1} f(n)^{-1}=\infty\quad\hbox{and}\quad f(n)\ge n\,\log n
		\qquad \hbox{for all sufficiently large $n$}.
	\end{equation}

For parameters $C,K \ge 1$, we introduce the subsets of $Q_0$
\begin{align*}
	A_n &=A_n^C:=\Bigl\{(r,x)\in Q_0:\ a_{n+1}(x)>Cf(n)\Bigr\},\\
	B_{n,1}&:=\Bigl\{(r,x)\in Q_0:\ \max_{1\le k\le n}a_k(x)> f(n)\Bigr\},\\
	B_{n,j}&=B_{n,j}^K:=\Bigl\{(r,x)\in Q_0:\ \max_{1\le k\le Kn}a_k\bigl(x+w_j(r)\bigr)>f(n)\Bigr\},\quad \ 2\le j\le N,\\
	G_n&=G_n^{C,K}:=A_n\sm \bigl(\cup_{j=1}^N B_{n,j}\bigr).
\end{align*}
We denote by $Q_2^{C,K}$ the subset of $(r,x)\in Q_1$
such that $(r,x)\in G_n^{C,K}$ for infinitely many even $n$ and for infinitely many odd $n$.

\begin{prop}\label{prop:ae}
Let $\phi(t):=\psi(\log t)\log t$.	
There exists $K\ge1$ such that for every $A>0$ there exists $C\in\N$ with the following property:
when $(r,x)\in Q_2^{C,K}$, the corresponding lattice $\Lambda$ satisfies
$$
E(\Lambda,t)>A\phi(t)
$$
and
$$
E(\Lambda,t')<-A\phi(t')
$$
for arbitrarily large $t$ and $t'$.
\end{prop}

\begin{proof}
We estimate each of the terms in the sum \eqref{eq:sss} separately and distinguish two cases:
\begin{itemize}
	\item \emph{Case 1:} $B$ has a side which is not parallel to any other side. We number the classes so that
	$I_1=\{i\}$ consists of such a side.
	\item \emph{Case 2:} every side of $B$ is parallel to another side. Then $I_1=\{i,i'\}$, and we put
	$\rho:=c_{i'}/c_i$ with $c_i$ as in Section~\ref{sec:red}.
\end{itemize}
Let $(r,x)\in Q_2^{C,K}$, and let $n$ be large with $(r,x)\in G_n$. 
For simplicity, we write $a_k=a_k(x)$, $q_k=q_k(x)$,
$\kappa_n=\kappa_n(x)$, and let $\bar\mu$ be as in Lemma~\ref{lem:Eupper}.
We first show that, for suitable $n$, we can choose $t$ such that
\begin{equation}\label{eq:tprop}
t\asymp q_{n+1},\qquad \hbox{and}\qquad
\sum_{s\in I_1}\epsilon_sE_s(\Lambda,t)\ \ge\ c_1\,a_{n+1}-O\bigl(f(n)\bigr),
\end{equation}
with $c_1>0$ and the implied constant independent of $C$. In Case 1, this holds for the $n$ of one parity;
in Case 2, it holds for every $n$.

\medskip

\par{\it Case 1:} We pick $t$ so that
\begin{equation}\label{eq:t}
t\in \bigl[\bar\mu^{-1}(8\|q_nx\|)^{-1}- |\lambda_i|^{-1} q_n^{-1},\bar\mu^{-1}(8\|q_nx\|)^{-1}\bigr]
\quad\hbox{such that}\quad
\{q_n \lambda_i t\} = \tfrac12 .
\end{equation}
The size of the interval guarantees that such $t$ exists.
By \eqref{CF1} and \eqref{CF3}, we have 
$$
\bar\mu t\le (8\|q_nx\|)^{-1}\le q_n(a_{n+1}+2)/8\le 3q_{n+1}/8,
$$
and 
$$
t\gg \|q_nx\|^{-1}\ge a_{n+1}q_n\gg q_{n+1}.
$$
Since $\omega(q_n\lambda_it)=0$ and $\kappa_n\le a_{n+1}^{-1}\le\frac18$
due to definition of $A_n$,
Corollary~\ref{lem:quadratic} applies in its  form~\eqref{eq:centred2}:
$$
\epsilon_iE_i(\Lambda, t) = \epsilon_i(-1)^n\Xi_i\, \frac{\kappa_n}{2q_n^2}\, t^2 + O\bigl(\Sigma_{n}(x)\bigr).
$$
The sign of $\Xi_i$ depends only on $u$. Let $n$ be of the parity for which $\epsilon_i(-1)^n\Xi_i>0$. 
By Proposition~\ref{p:cont}(b), the
definition of $B_{n,1}$ and \eqref{eq:f},
\begin{equation}\label{eq:omm}
\Sigma_n(x)\le {2}{(\log2)^{-1}}\,n\log n+\max_{k\le n}a_k\ll f(n).
\end{equation}
From our choice
of $t$, we obtain for some $c_1>0$,
$$
\epsilon_iE_i(\Lambda, t) \ge c_1\,\frac{\|q_n x\|^{-1}}{q_n}-O(f(n))\ge c_1\,a_{n+1}-O\bigl(f(n)\bigr),
$$
where we used that $\|q_nx\|^{-1}\ge a_{n+1}q_n$. This gives \eqref{eq:tprop}. Similarly, for $n$ of the other
parity, we obtain 
$$
\epsilon_iE_i(\Lambda,t)\le -c_1\,a_{n+1}+O\bigl(f(n)\bigr).
$$

\medskip

\par{\it Case 2:} We put $\mu_s:=\mu_s^+-\mu_s^->0$ for $s\in\{i,i'\}$, which is the
factor in the first term of \eqref{eq:quadratic}. Let $\delta:=\delta(\rho)$ and $L:=L(\rho)$ be as in
Lemma~\ref{lem:kron} and $\varepsilon_*\in (0,1/8)$ sufficiently small to be chosen later. 
Let 
\begin{equation}\label{eq:T}
T:=\varepsilon_*\,\bar\mu^{-1}\|q_nx\|^{-1}.
\end{equation}
Since
$(2q_{n+1})^{-1}\le\|q_nx\|\le q_{n+1}^{-1}$ by \eqref{CF1} and \eqref{CF3}, we have 
\begin{equation}\label{eq:TT}
\varepsilon_* \bar\mu^{-1} q_{n+1}\le T\le 2\varepsilon_* \bar\mu^{-1} q_{n+1}.
\end{equation}
As $t$ runs over
$[T/2,T]$, the number $z:=q_n\lambda_it$ runs over an interval of length $q_n|\lambda_i|T/2\ge L$ for large $n$. By
Lemma~\ref{lem:kron} (its first statement if $\epsilon_i=1$ and its second statement if $\epsilon_i=-1$), we can choose
$t\in[T/2,T]$ such that $0\le\epsilon_i\Omega_1(z),\epsilon_i\Omega_2(z)\le\frac14$ and $\max(\epsilon_i\Omega_1(z),\epsilon_i\Omega_2(z))\ge \delta$. Then
\begin{equation}\label{eq:Ychoice}
\epsilon_i\bigl(\mu_i\Omega_1(z)+\mu_{i'}\Omega_2(z)\bigr)\ \ge\  \delta\min(\mu_{i},\mu_{i'}) .
\end{equation}
It follows from \eqref{eq:TT} that  $t\asymp q_{n+1}$.
By \eqref{eq:parallel}, $q_n\lambda_{i'}t=-\rho z$ and $\epsilon_{i'}=-\epsilon_i$. Since $|\Omega_2(z)|\le\frac14$,
$\rho z\notin\Z$, and we get
$$
\omega(q_n\lambda_it)=\Omega_1(z)\in [-\tfrac14, \tfrac14]\qquad\hbox{and}\qquad \omega(q_n\lambda_{i'}t)=-\Omega_2(z)\in [-\tfrac14, \tfrac14].
$$
Hence, Corollary~\ref{lem:quadratic} applies to both sides $s\in\{i,i'\}$, with $\vartheta=x$, $\lambda=\lambda_s$ and
$\mu^\pm=\mu_s^\pm$, since $\kappa_n\le a_{n+1}^{-1}\le\frac18$ and
$|\mu_s^\pm|\,t\le\bar\mu T=\varepsilon_*\|q_nx\|^{-1}\le(8\|q_nx\|)^{-1}$. Adding \eqref{eq:quadratic} for $s=i$ and $s=i'$, we obtain
$$
\epsilon_iE_i(\Lambda,t)+\epsilon_{i'}E_{i'}(\Lambda,t)
=\epsilon_i\bigl(\mu_i\Omega_1(z)+\mu_{i'}\Omega_2(z)\bigr)\frac{t}{q_n}+R_n(t)+O\bigl(\Sigma_n(x)\bigr),
$$
where 
\begin{equation}\label{eq:R}
R_n(t):=\frac{(-1)^{n}\kappa_n\bigl(\epsilon_i\Xi_i+\epsilon_{i'}\Xi_{i'}\bigr)}{2\,q_n^{2}}\;t^{2}
\end{equation}
is estimated as 
\begin{equation}\label{eq:Rest}
|R_n(t)|\le\kappa_n\bar\mu^2\,\frac{t^2}{q_n^2}=\bigl(\bar\mu t\|q_nx\|\bigr)\,\frac{\bar\mu t}{q_n}\le\varepsilon_*\bar\mu\,\frac{t}{q_n}.
\end{equation}
If we take $\varepsilon_*\le\delta\min(\mu_{i},\mu_{i'})/(2\bar\mu)$,
it follows from \eqref{eq:omm}, \eqref{eq:Ychoice} and \eqref{eq:Rest}
that 
$$
\epsilon_iE_i(\Lambda,t)+\epsilon_{i'}E_{i'}(\Lambda,t)\ \ge\ \frac{\delta\min(\mu_{i},\mu_{i'})}{2}\,\frac{t}{q_n}-O\bigl(f(n)\bigr).
$$
Since 
\begin{equation}\label{eq:estimate}
t/q_n\ge T/(2q_n)\ge \varepsilon_* q_{n+1}/(2\bar\mu q_n)\ge \varepsilon_*\,a_{n+1}/(2\bar\mu),
\end{equation}
this gives \eqref{eq:tprop}.

Similarly, using the other statement of Lemma~\ref{lem:kron}, we can choose $t\in[T/2,T]$ such that
$|\Omega_1(z)|\le\frac14$, $|\Omega_2(z)|\le\frac14$ and 
$$
\epsilon_i\bigl(\mu_i\Omega_1(z)+\mu_{i'}\Omega_2(z)\bigr)\le-\delta\min(\mu_{i},\mu_{i'}),
$$
and then
$$
\epsilon_iE_i(\Lambda,t)+\epsilon_{i'}E_{i'}(\Lambda,t)\le -c_1\,a_{n+1}+O(f(n)).
$$

Now treat the terms $E_i(\Lambda,t)$ with $i\notin I_1$.
Note that in both cases, $t\asymp q_{n+1}$, so that, by Proposition~\ref{p:cont}(a)
and \eqref{CF2}, we have 
$n\asymp\log t.$
Then also, by \eqref{eq:psi0},
$$
f(n)\asymp \log t\cdot \psi(\log t)=\phi(t).
$$
For a side $s\in I_j$, since $|\mu_s^\pm|\,t\le\bar\mu\,t\le q_{n+1}$,
Lemma~\ref{lem:1dupper} combined with \eqref{eq:negD} gives
$$
E_s(\Lambda,t)\ll\Gamma_{q_{n+1}}(\vartheta_j).
$$
Let $\ell$ be the index with $q_\ell(\vartheta_j)\le q_{n+1}<q_{\ell+1}(\vartheta_j)$. Since $q_\ell(\vartheta_j)\ge 2^{(\ell-1)/2}$ by \eqref{CF2} and $\log q_{n+1}\le H(n+1)$ by Proposition~\ref{p:cont}(a), we have
$\ell+1\le Kn$ for a constant $K$ depending only on $H$. This is our choice of the
parameter $K$; note that $K$ does not depend on $C$ and $A$. Since $q_{n+1}/q_\ell(\vartheta_j)<a_{\ell+1}(\vartheta_j)+1$ by \eqref{CF1},
it follows from the definition of $B_{n,j}$, Proposition~\ref{p:cont}(b) and \eqref{eq:f} that
$$
\Gamma_{q_{n+1}}(\vartheta_j)=\sum_{k<\ell}a_{k+1}(\vartheta_j)+\frac{q_{n+1}}{q_\ell(\vartheta_j)}\ \le\ \sum_{k=1}^{Kn}a_k(\vartheta_j)+1\ \ll\ Kn\log(Kn)+f(n)\ \ll\ f(n).
$$
Therefore, 
\begin{equation}\label{eq:ess}
E_s(\Lambda,t)=O(f(n))\qquad\hbox{for $s\notin I_1$.}
\end{equation}
Since $a_{n+1}>Cf(n)$, combining 
\eqref{eq:tprop}, \eqref{eq:ess} and \eqref{eq:sss}, we obtain
$$
E(\Lambda, t)\ >\ c_1\,C f(n) -O(f(n))\ge c'_1\,C \phi(t) -O(\phi(t)),
$$
where $c_1,c_1'>0$ and the implied constant are independent of $C$. Choosing the parameter $C$ sufficiently large, we obtain
$E(\Lambda,t)>A\phi(t)$. Since $(r,x)\in G_n$ for infinitely many $n$ of each parity, this holds for arbitrarily
large $t$. Similarly, using the negative bounds above (for $n$ of the other parity in Case 1, and for every $n$ in
Case 2), we obtain $E(\Lambda,t)<-A\phi(t)$ for arbitrarily large $t$.
\end{proof}

\subsection{Borel--Cantelli argument}
For a square $P\subset Q_0$, we write 
$$
\nu_{P}(S):=|S\cap P|/|P|
$$
for the normalized Lebesgue
measure on $P$.

\begin{lem}\label{lem:moments}
There are absolute constants $\beta_1,\beta_2>0$ such that for any square
$P\subset Q_0$, all $C\ge1$ and all sufficiently large $n\ne m$ (depending on $P$ and $K$),
\begin{align}
	\nu_{P}(G_n)\ &\le\ {\beta_2}\, (C f(n))^{-1}, \label{eq:second} \\
	\nu_{P}(G_n\cap G_m)\ &\le\ {\beta_2}\, (C f(n))^{-1} \;(C f(m))^{-1}, \label{eq:second2} \\
\nu_{P}(G_n)\ &\ge\ {\beta_1}\,(C f(n))^{-1}. \label{eq:first}
\end{align}
\end{lem}

\begin{proof}
Let $P=J_r\times J_x$ with $|J_r|=|J_x|=h$. We have $G_n\subset A_n$ and
$$
A_n\cap P=J_r\times\bigl(J_x\cap\{a_{n+1}>Cf(n)\}\bigr),
$$
so that the first bound of Lemma~\ref{lem:cyl} gives that
for $n\ge n_0(h)$,
$$
\nu_{P}(A_n)\asymp \bigl(Cf(n)\bigr)^{-1},
$$
which implies \eqref{eq:second}. Similarly, for $n>m\ge n_0(h)$, the second bound of Lemma~\ref{lem:cyl} gives
$$
\nu_{P}(G_n\cap G_m)\le\nu_{P}(A_n\cap A_m)\ll (Cf(n))^{-1}(Cf(m))^{-1},
$$
which is \eqref{eq:second2}.

For \eqref{eq:first}, we fix $\beta_1>0$ such that $\nu_{P}(A_n)\ge 2\beta_1(Cf(n))^{-1}$ for $n\ge n_0(h)$, and
show that the sets $B_{n,j}$ remove only a small part of $A_n$. We have
$$
A_n\cap B_{n,1}\cap P\subset \bigcup_{k=1}^n 
J_r\times\bigl(J_x\cap\{a_{n+1}>Cf(n),\ a_k>f(n)\}\bigr),
$$
and by the second bound of Lemma~\ref{lem:cyl} (applied with $m=k-1$),
$$
\nu_{P}(A_n\cap B_{n,1})\ \ll\ \frac{1}{h}\sum_{k=1}^n \frac{h+O(2^{-k})}{Cf(n)^2}\ \ll_h\ \frac{n}{Cf(n)^2}=\frac{1}{Cf(n)\,\psi(n)}.
$$
Let $2\le j\le N$. For fixed $x$, the map $r\mapsto x+w_j(r)$ is a diffeomorphism of $J_r$ onto an interval
$J_j(x)$ with $|J_j(x)|\ll h$, and $|w_j'|\gg1$ on $Q_0$. Hence, by the first bound of Lemma~\ref{lem:cyl},
$$
\bigl|\{r\in J_r:\ a_k(x+w_j(r))>f(n)\}\bigr|\ \ll\ \bigl|J_j(x)\cap\{a_k>f(n)\}\bigr|\ \ll\ \frac{h+O(2^{-k})}{f(n)}.
$$
Integrating over $x\in J_x\cap\{a_{n+1}>Cf(n)\}$ and summing over $k\le Kn$, we obtain
$$
\nu_{P}(A_n\cap B_{n,j})\ \ll\ \frac{1}{h^2}\sum_{k=1}^{Kn}\frac{h+O(2^{-k})}{f(n)}\cdot\frac{h}{Cf(n)}\ \ll_h\ \frac{1}{Cf(n)\,\psi(n)}.
$$
Since $\psi(n)\to\infty$, it follows that for $n\ge n_0(h)$,
$$
\nu_{P}(G_n)\ \ge\ \nu_{P}(A_n)-\sum_{j=1}^N\nu_{P}(A_n\cap B_{n,j})\ \ge\ \frac{2\beta_1-O_h\bigl(\psi(n)^{-1}\bigr)}{Cf(n)}
\ \ge\ \frac{\beta_1}{Cf(n)},
$$
which proves \eqref{eq:first}. Note that $n_0(h)$ does not depend on $C$.
\end{proof}

\begin{lem}\label{lem:io}
For all $C,K\ge1$, the sets $\limsup_{n\ \mathrm{even}} G_n$ and $\limsup_{n\ \mathrm{odd}} G_n$ have full measure in $Q_0$,
that is, the sets $Q_2^{C,K}$ have full measure in $Q_0$.
\end{lem}

\begin{proof}
We follow the standard approach in metric Diophantine approximation 
developed to study $\limsup$-sets (see, for example, \cite{BDV}).
Let $P\subset Q_0$ be a general square.  
We fix $n_0$ so large that the estimates of Lemma~\ref{lem:moments}
hold for $m,n\ge n_0$. For $\ell\in\{0,1\}$ and $L>n_0$, let
$$
\mathcal N_L:=\{n_0\le n\le L:\ n\equiv \ell\pmod 2\}\quad\hbox{and}\quad
\mathcal N:=\{n\ge n_0:\ n\equiv \ell\pmod 2\}.
$$
Then $\sum_{n\in \mathcal N} \nu_{P}(G_n)= \infty$ by \eqref{eq:first}, since $\sum_n f(n)^{-1}=\infty$ and $f$ is nondecreasing, so that the sums over even and over odd $n$ both diverge,
and by \cite[Proposition~2]{BDV},
$$
\nu_{P}\Big({\limsup}_{n\in\mathcal{N}} G_n\Big)
\ge \limsup_{L\to\infty} \frac{\Bigl(\sum_{n\in\mathcal N_L}\nu_{P}(G_n)\Bigr)^2}{\sum_{n,m\in\mathcal N_L}\nu_{P}(G_n\cap G_m)}.
$$
Let $S_L:=\sum_{n\in\mathcal N_L}(Cf(n))^{-1}$.
We deduce from Lemma~\ref{lem:moments} that 
$$
\nu_{P}\Big({\limsup}_{n\in\mathcal{N}} G_n\Big)
\ge \lim_{L\to\infty} \frac{(\beta_1S_L)^2}{\beta_2S_L+\beta_2S_L^2}= {\beta_1^2}/{\beta_2}.
$$
Let us consider the set $F=Q_0\sm \big({\limsup}_{n\in\mathcal{N}} G_n\big)$.
By the above estimate 
$$
|F\cap P|\le(1-\beta)|P|\quad\hbox{for all squares $P\subset Q_0$,}
$$
where $\beta:=\beta_1^2/\beta_2$ is independent of $P$.
If
$|F|>0$, then by the Lebesgue density theorem there is a point $z$ in the interior of $Q_0$ such that
$|F\cap P|/|P|\to1$ for squares $P$ centered at $z$ with side tending to $0$, which contradicts the
previous bound. Hence $|F|=0$. Since $Q_1$ has full measure in $Q_0$, so does $Q_2^{C,K}$.
\end{proof}

\subsection{Proof of Theorem~\ref{thm:ae}}\label{sec:ae-proof}
We first prove part (a). Suppose that the series in \eqref{eq:psisum} diverges. 
Since $\psi$ is nondecreasing, this implies that
\begin{equation}\label{eq:sum}
\sum_{k\ge 1} \psi(2^k)^{-1}=\infty.
\end{equation}

We reduce to the case when additionally $\psi(x)\ge\log x$.	
Let 
$$
\tilde\psi(x):=\max(\psi(x),\log x)\quad\hbox{and}\quad 
\tilde\phi(t):=\tilde\psi(\log t)\log t.
$$
Then $\tilde\psi$ is
nondecreasing, satisfies \eqref{eq:psi}, and $\tilde\psi\ge\psi$.
Suppose that $\sum_{n\ge 2} (n\tilde\psi(n))^{-1}<\infty$.
Then also $\sum_{k\ge 1} \tilde\psi(2^k)^{-1}<\infty$.
Since $\tilde \psi$ is nondecreasing,
\begin{equation}\label{eq:s}
n \tilde\psi(2^n)^{-1}\le 2\sum_{n/2\le k\le n}  \tilde\psi(2^k)^{-1}
\le 2\sum_{k\ge n/2}  \tilde\psi(2^k)^{-1}\to 0.
\end{equation}
This implies that $\tilde\psi(2^n)>\log 2^n$, and hence $\tilde\psi(2^n)=\psi(2^n)$ for sufficiently large $n$.
However, this contradicts \eqref{eq:sum}. Hence, we conclude that 
$\sum_{n\ge 2} (n\tilde\psi(n))^{-1}=\infty$.
When we prove that $\pm\infty\in\rS_{\tilde\phi}(\Lambda)$, 
then since $\tilde\phi\ge\phi$,
also $\pm\infty\in\rS_{\phi}(\Lambda)$.

Now we assume that $\psi(x)\ge\log x$.
Let $K$ be as in Proposition~\ref{prop:ae}, and let
$$
Q_3:=\bigcap_{C\in\N}Q_2^{C,K}.
$$
By Lemma~\ref{lem:io}, $Q_3$ has full measure in $Q_0$.
Let $(r,x)\in Q_3$ and let $\Lambda$ be the corresponding lattice. For $A>0$, let $C=C(A)$ be as in
Proposition~\ref{prop:ae}. Since $(r,x)\in Q_2^{C,K}$,
we get
$$
E(\Lambda,t)>A\phi(t)\qquad\hbox{and}\qquad E(\Lambda,t')<-A\phi(t')
$$
for arbitrarily large $t$ and $t'$. Since $A$ is arbitrary, this shows that $\pm\infty\in\rS_\phi(\Lambda)$ with $\phi(t)=\psi(\log t)\log t$. Hence, Lemma~\ref{prop:interval} gives $\rS_\phi(\Lambda)=[-\infty,+\infty]$.
This proves part (a).

We now prove part (b). Suppose that the series in \eqref{eq:psisum} converges. Since $\psi$ is nondecreasing, $\sum_{k\ge 1} \psi(2^k)^{-1}<\infty$. As in \eqref{eq:s}, we deduce that 
$\psi(2^k)/k\to\infty$ and $\psi(n)/\log n\to\infty$.
Let $f(n):=n\,\psi(n)$ and $\e>0$. 
By Proposition~\ref{p:cont}(d)
applied to $\varrho(n)=\e f(n)$, for almost all $z$, we have
$$
a_k(z)\le\e f(k)\qquad \hbox{for all sufficiently large $k$.}
$$
Together with Proposition~\ref{p:cont}(b), this gives
$$
\sum_{k\le m}a_k(z)=o(f(m))\qquad \hbox{for almost all $z$.}
$$
By Lemma~\ref{lem:Eupper},
$$
|E(\Lambda,t)|\ll1+\sum_{j=1}^N\Gamma_{\bar\mu t+1}(\vartheta_j).
$$
By \eqref{CF2}, the summation in $\Gamma_{\bar\mu t+1}(\vartheta_j)$
runs over $a_k(\vartheta_j)$ with $k\le c\, \log t$ for some $c>0$.
Hence, using \eqref{eq:psi}, we deduce that for almost all $\vartheta_j$,
$$
\Gamma_{\bar\mu t+1}(\vartheta_j)=o\bigl(f(\lceil c\, \log t\rceil)\bigr)=o(\phi(t)).
$$
As above, Fubini's theorem shows that for almost all
$\Lambda$ all $\vartheta_j$ satisfy this property. 
Hence, we get $E(\Lambda,t)=o(\phi(t))$, that is, $\rS_\phi(\Lambda)=\{0\}$, as required.

\section{Hausdorff dimension estimates}\label{sec:hd}

In this section we prove Theorem~\ref{thm:hd}. Throughout, $B$ is a closed convex polygon containing the origin
in its interior, and we use the notation of Sections~\ref{sec:red}--\ref{sec:ae}. We fix the numbering of the
classes $I_1,\ldots,I_N$ of parallel sides; the class $I_1$ plays a special role in the proof of the lower bounds.
For $0<\gamma<1$ we put
$$
\tau:=\frac{1}{1-\gamma}\in(1,\infty),\qquad\hbox{so that}\qquad \gamma=1-\frac1\tau\quad\hbox{and}\quad
d(\gamma)=2+\frac{2}{1+\tau}.
$$
We use these notations throughout this section.

Since the Hausdorff dimension is countably stable and invariant under bi-Lipschitz maps, we estimate it
locally, and it is sufficient to carry out the computations in a coordinate chart. We use the coordinates
$(u,r,\xi)$ of \eqref{eq:coords} with $u\in U$, where $U$ is the set of unit vectors introduced in
Section~\ref{sec:ae}, and the lattices $\Lambda(u,r,\xi)$ as in Section~\ref{sec:ae}. 
Since the complement of $U$ is finite and the primitive vectors of a lattice have infinitely many directions, every lattice has such coordinates, and the map
$(u,r,\xi)\mapsto\Lambda(u,r,\xi)$ is a local diffeomorphism.
Identifying open arcs of the unit circle with intervals, we work in small boxes $\mathcal V=J_u\times J_r\times J_\xi$,
where $J_u\subset U$ is an open arc and $J_r,J_\xi$ are bounded open intervals, such that $\overline{\mathcal V}\subset U\times(0,\infty)\times\R$ and this map is
bi-Lipschitz on $\overline{\mathcal V}$. Countably many sets $\Lambda(\mathcal V)$ cover $\X$, and $\mathcal V$ can be chosen so that
$\Lambda(\mathcal V)$ is contained in any given nonempty open subset of $\X$.

We write $\vartheta_j=\vartheta_j(u,r,\xi)$ for the slope of the class $I_j$ introduced in \eqref{eq:t1}. Explicitly,
\begin{equation}\label{eq:slopes}
\vartheta_j=-\frac\xi r-\frac{\Theta_j(u)}{r^2},\qquad
\vartheta_j=\vartheta_1+\frac{\zeta_j(u)}{r^2},\qquad \zeta_j(u)\ne0\quad(2\le j\le N).
\end{equation}
By Lemma~\ref{lem:Xotimes}, $\Lambda(u,r,\xi)\in\X^{\otimes}$ if and only if
$\vartheta_1,\ldots,\vartheta_N\notin\Q$. For each $j$, the map
\begin{equation}\label{eq:fj}
F_j(u,r,\xi):=\bigl(u,r,\vartheta_j(u,r,\xi)\bigr)
\end{equation}
is a diffeomorphism of $U\times(0,\infty)\times\R$ onto itself, with inverse
$(u,r,x)\mapsto\bigl(u,r,-rx-\Theta_j(u)/r\bigr)$. For $j=1$ and fixed $u$, these are the
coordinates $(r,x)$, $x=\vartheta_1$, of Section~\ref{sec:ae}.

\subsection{Proof of the upper bound}\label{ss:upper}

We use the upper bound of Lemma~\ref{lem:Eupper}, with $\bar\mu$ as defined there.

\begin{lem}\label{lem:Gammastar}
Let $\tau'>1$, and let $\vartheta$ be irrational with $a_{k+1}\le q_k^{\tau'-1}$ for all sufficiently large $k$.
Then
$$
\Gamma_{Q}(\vartheta)\ \ll\ Q^{1-1/\tau'}\qquad(Q\ge1),
$$
where the implied constant depends only on $\vartheta$ and $\tau'$.
\end{lem}

\begin{proof}
We use the elementary inequality
\begin{equation}\label{eq:minineq}
\min\bigl(x^{\tau'-1},\,Q/x\bigr)\le Q^{1-1/\tau'}\qquad(x,Q>0).
\end{equation}
Let $k_0$ be such that $a_{k+1}\le q_k^{\tau'-1}$ for $k\ge k_0$. We have
$$
\Gamma_{Q}(\vartheta)=\sum_{k<K}a_{k+1}+Q/q_K,\qquad\hbox{where $q_K\le Q<q_{K+1}$. }
$$
The partial quotients $a_{k+1}$
with $k<k_0$ contribute $O(1)$. For $k_0\le k<K$, we have $a_{k+1}\le q_k^{\tau'-1}$ and $a_{k+1}\le q_{k+1}/q_k$ by \eqref{CF1}, so
that $a_{k+1}\le q_{k+1}^{1-1/\tau'}$ by \eqref{eq:minineq}. Since the $q_k$'s grow exponentially by \eqref{CF2}, 
$$
\sum_{k_0\le k<K}a_{k+1}\ \le\ \sum_{k<K}q_{k+1}^{1-1/\tau'}\ \ll\ q_K^{1-1/\tau'}\ \le\ Q^{1-1/\tau'}.
$$
For the last term, we have $Q/q_K<q_{K+1}/q_K<a_{K+1}+1$. If $K<k_0$, this is $O(1)$. If $K\ge k_0$, then
$Q/q_K\le 2q_K^{\tau'-1}$, so that 
$$
Q/q_K\le2\min(q_K^{\tau'-1},Q/q_K)\le 2Q^{1-1/\tau'}
$$
by \eqref{eq:minineq}.
This proves the lemma.
\end{proof}

\begin{lem}\label{lem:small}
Let $\Lambda=\Lambda(u,r,\xi)\in\X^{\otimes}$ with $u\in U$, and let $\tau'>1$. If $\vartheta_j\notin\rJ(\tau')$ for $1\le j\le N$, then
$$
|E(\Lambda,t)|\ \ll_\Lambda\ t^{1-1/\tau'}\qquad(t\ge1).
$$
In particular, if $1<\tau'<\tau$, then $E(\Lambda,t)=o(t^\gamma)$ and $\rS^\gamma(\Lambda)=\{0\}$.
\end{lem}

\begin{proof}
Since $\vartheta_j\notin\rJ(\tau')$, Lemma~\ref{l:well} implies that $a_{k+1}(\vartheta_j)<q_k(\vartheta_j)^{\tau'-1}$ for all sufficiently
large $k$. Hence, each $\vartheta_j$ satisfies the assumption of Lemma~\ref{lem:Gammastar}, and it follows that
$$
\Gamma_{\bar\mu t+1}(\vartheta_j)\ll_\Lambda1+t^{1-1/\tau'}
$$
for every $j$. Now the bound for $E(\Lambda,t)$ follows from
Lemma~\ref{lem:Eupper}. If $\tau'<\tau$, then $1-1/\tau'<1-1/\tau=\gamma$, so that $E(\Lambda,t)=o(t^\gamma)$ as $t\to\infty$.
\end{proof}

\begin{proof}[Proof of the upper bounds in Theorem~\ref{thm:hd}]
By Remark~\ref{rem:incl}, all the upper bounds in Theorem~\ref{thm:hd} follow from the estimate
$\dim_H\{\rS^\gamma\ne\{0\}\}\le d(\gamma)$. It suffices to bound the dimension of the set of
$\Lambda\in\Lambda(\mathcal V)$ with $\rS^\gamma(\Lambda)\ne\{0\}$, where $\mathcal V=J_u\times J_r\times J_\xi$ is a
box as above. For $T\subset\R$, we write
$$
\mathcal V_j(T):=\{(u,r,\xi)\in\mathcal V:\ \vartheta_j\in T\}.
$$
Since the map $(u,r,x)\mapsto\Lambda\bigl(F_j^{-1}(u,r,x)\bigr)$
is locally Lipschitz, it follows from the product formula
\cite[7.3]{Fal} that
\begin{equation}\label{eq:slice}
\dim_H\Lambda(\mathcal V_j(T))\ \le\ 2+\dim_H T.
\end{equation}
By Lemma~\ref{lem:Xotimes},
$$
\Lambda(\mathcal V)\sm\X^{\otimes}=\bigcup_j\bigcup_{c\in\Q}\Lambda\bigl(\mathcal V_j(\{c\})\bigr),
$$
so that the Hausdorff dimension of this set is at most $2$ by \eqref{eq:slice}.
Fix $\tau'\in(1,\tau)$. By Lemma~\ref{lem:small}, 
$$
\bigl\{ \Lambda\in\Lambda(\mathcal V)\cap\X^{\otimes}:\, \rS^\gamma(\Lambda)\ne\{0\} \bigr\}\subset \bigcup_j\Lambda\bigl(\mathcal V_j(\rJ(\tau'))\bigr),
$$
so that it follows from the Jarn\'ik--Besicovitch theorem \eqref{eq:w2} and \eqref{eq:slice} that this set has dimension at most $2+2/(1+\tau')$. Letting $\tau'\to\tau$, we obtain the upper bound $2+2/(1+\tau)=d(\gamma)$.
\end{proof}

\subsection{Deviations of both signs}\label{ss:dev}

The following proposition is obtained by the argument of the proof of Proposition~\ref{prop:ae}, applied to a
fixed lattice. In contrast with Case~1 of that proof, we use the first term of \eqref{eq:quadratic} also when the
class $I_1$ consists of one side. Its sign is the sign of $\omega(q_n\lambda_it)$, which can be chosen, so that
deviations of both signs occur at every level $n$ and no condition on the parity of $n$ is needed.

\begin{prop}\label{prop:bothsigns}
Let $\Lambda=\Lambda(u,r,\xi)\in\X^{\otimes}$ with $u\in U$. We write 
$$
a_k=a_k(\vartheta_1),\quad
q_k=q_k(\vartheta_1),\quad \hbox{and}\quad \Delta_n:=1+\Sigma_n(\vartheta_1)+\sum_{j=2}^N\Gamma_{q_{n+1}}(\vartheta_j).
$$
Then for every sufficiently large $n$ with $a_{n+1}\ge8$, there exist $t,t'\asymp q_{n+1}$ such that
\begin{equation}\label{eq:bothsigns}
E(\Lambda,t)\ \ge\ c_1\,a_{n+1}-O(\Delta_n)\qquad\hbox{and}\qquad
E(\Lambda,t')\ \le\ -c_1\,a_{n+1}+O(\Delta_n),
\end{equation}
where $c_1>0$ and the implied constants depend only on $\Lambda$.
\end{prop}

\begin{proof}
We estimate each of the terms in the sum \eqref{eq:sss} separately and distinguish two cases:
\begin{itemize}
	\item \emph{Case 1:} the class $I_1$ consists of one side, $I_1=\{i\}$.
	\item \emph{Case 2:} the class $I_1$ consists of two parallel sides, $I_1=\{i,i'\}$, and we put
	$\rho:=c_{i'}/c_i$ with $c_i$ as in Section~\ref{sec:red}.
\end{itemize}
We use notation from Proposition~\ref{prop:ae}.
In particular, we choose $T$ as in \eqref{eq:T} (with $x=\vartheta_1$), depending on $\varepsilon_*\in (0,1/8)$ to be chosen later.
We note that as $t$ runs over $[T/2,T]$, the number $q_n\lambda_it$ runs over an interval of length $q_n|\lambda_i|T/2$, which
tends to infinity as $n\to\infty$, so that $\omega(q_n\lambda_it)$ admits all values. We use notations 
$\mu_s:=\mu_s^+-\mu_s^->0$, 
and $\bar\mu$ is as in Lemma~\ref{lem:Eupper}.

We first show that, for
every sufficiently large $n$ with $a_{n+1}\ge8$, we can choose $t$ such that
\begin{equation}\label{eq:tprop2}
t\asymp q_{n+1},\qquad \hbox{and}\qquad
\sum_{s\in I_1}\epsilon_sE_s(\Lambda,t)\ \ge\ c_1\,a_{n+1}-O\bigl(\Sigma_n(\vartheta_1)\bigr),
\end{equation}
with $c_1>0$. The other inequality is proved similarly.

\medskip

\par{\it Case 1:} For large $n$, we can choose $t\in[T/2,T]$ such that
$$
\omega(q_n\lambda_it)=\tfrac14\,\epsilon_i .
$$
Then Corollary~\ref{lem:quadratic} applies with $\vartheta=\vartheta_1$, $\lambda=\lambda_i$ and $\mu^\pm=\mu_i^\pm$, since
$\kappa_n(\vartheta_1)\le a_{n+1}^{-1}\le\frac18$ and 
$$
|\mu_i^\pm|\,t\le\bar\mu T=\varepsilon_*\|q_n\vartheta_1\|^{-1}\le(8\|q_n\vartheta_1\|)^{-1}.
$$
We obtain
$$
\epsilon_iE_i(\Lambda,t)=\frac{\mu_i}{4}\,\frac{t}{q_n}+R_n(t)+O\bigl(\Sigma_n(\vartheta_1)\bigr),
\qquad
R_n(t):=\frac{(-1)^{n}\epsilon_i\kappa_n(\vartheta_1)\,\Xi_i}{2\,q_n^{2}}\;t^{2},
$$
and, as in the proof of Proposition~\ref{prop:ae}, $|R_n(t)|\le\varepsilon_*\bar\mu\,t/q_n$.
If we take $\varepsilon_*\le\mu_i/(8\bar\mu)$, it follows that
$$
\epsilon_iE_i(\Lambda,t)\ \ge\ \frac{\mu_i}{8}\,\frac{t}{q_n}-O\bigl(\Sigma_n(\vartheta_1)\bigr).
$$
Using the estimate \eqref{eq:estimate}, we deduce \eqref{eq:tprop2}. 

\medskip

\par{\it Case 2:} 
Here we proceed exactly as in Case 2 of Proposition~\ref{prop:ae} and 
conclude that
$$
\epsilon_iE_i(\Lambda,t)+\epsilon_{i'}E_{i'}(\Lambda,t)\ \ge\ \frac{\delta\min(\mu_{i},\mu_{i'})}{2}\,\frac{t}{q_n}-O\bigl(\Sigma_n(\vartheta_1)\bigr),
$$
which implies \eqref{eq:tprop2}. 

\medskip

Now we treat the terms $E_s(\Lambda,t)$ with $s\notin I_1$. Note that in both cases, $t,t'\in[T/2,T]$, so that
$t,t'\asymp q_{n+1}$ by \eqref{eq:TT}. For a side $s\in I_j$, $j\ge2$, since $|\mu_s^\pm|\,t\le\bar\mu T\le q_{n+1}$,
Lemma~\ref{lem:1dupper} combined with \eqref{eq:negD} gives
$$
|E_s(\Lambda,t)|\ll\Gamma_{q_{n+1}}(\vartheta_j),
$$
and the same holds for $t'$. 
Combining the above bounds, we deduce the proposition.
\end{proof}

\begin{prop}\label{prop:fullnoparity}
Let $\Lambda=\Lambda(u,r,\xi)$ with $u\in U$, and suppose that 
$$
\vartheta_1\notin\Q\qquad\hbox{and}\qquad\vartheta_j\in\rD\quad\hbox{for $2\le j\le N$,}
$$
where $\rD$ is as in \eqref{eq:D}.
Suppose that for infinitely many $n$,
\begin{equation}\label{eq:dominant}
a_{n+1}\ge q_n^{\tau-1}\, \log q_n
\qquad\hbox{and}\qquad\Sigma_n(\vartheta_1)\,\le a_{n+1}^{1/2},
\end{equation}
where $a_{n+1}:=a_{n+1}(\vartheta_1)$ and $q_{n}:=q_{n}(\vartheta_1)$.
Then $\Lambda\in\X^{\otimes}$ and $\rS^{\gamma}(\Lambda)=[-\infty,+\infty]$.
\end{prop}

\begin{proof}
All slopes $\vartheta_j$ are irrational, so that $\Lambda\in\X^{\otimes}$ by Lemma~\ref{lem:Xotimes}.
We write $a_k=a_k(\vartheta_1)$ and $q_k=q_k(\vartheta_1)$. Then $q_n\to\infty$.
 Let $n$ be large and satisfy
\eqref{eq:dominant}. It follows from this condition that
$$
q_n\le a_{n+1}^{1/(\tau-1)}\qquad\hbox{and}\qquad
q_{n+1}\le(a_{n+1}+1)\,q_n\le 2a_{n+1}^{\tau/(\tau-1)}
$$
by \eqref{CF1}.
Since $\vartheta_j\in\rD$, we obtain for $j\ge2$,
$$
\Gamma_{q_{n+1}}(\vartheta_j)\le(\log q_{n+1})^2=O\bigl((\log a_{n+1})^2\bigr)=o(a_{n+1}).
$$
Also from \eqref{eq:dominant}, 
$$
\Sigma_n(\vartheta_1)\le a_{n+1}^{1/2}=o(a_{n+1}).
$$
Therefore, Proposition~\ref{prop:bothsigns} gives $t,t'\asymp q_{n+1}$ with
$$
E(\Lambda,t)\ \ge\ \tfrac12\,c_1\,a_{n+1}\qquad\hbox{and}\qquad E(\Lambda,t')\ \le\ -\tfrac12\,c_1\,a_{n+1}.
$$
Since $t,t'\ll q_{n+1}\le2a_{n+1}q_n$, it follows that
$$
\frac{E(\Lambda,t)}{t^\gamma}\ \gg\ \frac{a_{n+1}^{1-\gamma}}{q_n^\gamma}
\ \ge\ (\log q_n)^{1-\gamma}\,q_n^{(\tau-1)(1-\gamma)-\gamma}
\ =\ (\log q_n)^{1-\gamma}\ \longrightarrow\ +\infty.
$$
Since $t\gg q_{n+1}\to\infty$, this shows that 
$$
\limsup_{t\to\infty} E(\Lambda,t)/t^\gamma=+\infty.
$$
A similar argument with $t'$ gives
$$
\liminf_{t\to\infty} E(\Lambda,t)/t^\gamma=-\infty.
$$
Now Lemma~\ref{prop:interval} completes
the proof.
\end{proof}

\subsection{Mass transference and good rationals}\label{ss:mtp}

We use the Mass Transference Principle of Beresnevich and Velani:

\begin{thm}[{\cite[Theorem~2]{BV}}]\label{thm:mtp}
Let $x_i\in\R$ and $r_i>0$, $i\in\N$, with $r_i\to0$, and let $0<s\le1$. Suppose that for every open interval
$J\subset\R$,
$$
\Bigl|J\cap\limsup_{i\to\infty}B(x_i,r_i^{\,s})\Bigr|=|J|.
$$
Then for every open interval $J\subset\R$,
$$
\mathcal H^s\Bigl(J\cap\limsup_{i\to\infty}B(x_i,r_i)\Bigr)=\mathcal H^s(J).
$$
\end{thm}

Here $|\cdot|$ denotes the Lebesgue measure and $\mathcal H^s$ the $s$-dimensional Hausdorff measure.

A rational number $\beta=p/q$ in lowest terms with $q\ge2$ has exactly two
continued fraction expansions, $[a_0;a_1,\ldots,a_m]$ with $a_m\ge2$ and $[a_0;a_1,\ldots,a_m-1,1]$. Their digit
sums $a_1+\cdots+a_m$ are equal, and we denote this common value by $\Sigma(\beta)$. For an integer $\beta$ we
put $\Sigma(\beta)=0$. If $\vartheta$ is irrational and $n\ge1$ with $q_n\ge2$, then $p_n/q_n=[a_0;a_1,\ldots,a_n]$ with
$a_k=a_k(\vartheta)$. This is one of the two expansions of $p_n/q_n$, so that
\begin{equation}\label{eq:Sigmarho}
\Sigma(p_n/q_n)=a_1+\cdots+a_n=\Sigma_n(\vartheta).
\end{equation}

\begin{defn}
A rational number $\beta=p/q$ in lowest terms, $q\ge2$, is \emph{good} if
$$
|\beta|\le q\qquad\hbox{and}\qquad\Sigma(\beta)\le(\log q)^2.
$$
We denote by $\mathscr R$ the set of good rationals, write $q(\beta)$ for the denominator of $\beta$, and put,
for $\tau\ge1$,
$$
\mathscr W(\tau):=\limsup_{\beta\in\mathscr R}B\bigl(\beta,\, r_\beta \bigr)\qquad \hbox{with}\quad r_\beta:= q(\beta)^{-(1+\tau)}(\log q(\beta))^{-(1+\tau)/2}.
$$
\end{defn}

The condition $|\beta|\le q$ plays an auxiliary role:
it ensures that, for every $Q$, only finitely many good rationals $p/q$ have denominator at
most $Q$, since they satisfy $|p|\le q^2\le Q^2$. 
This, in particular, implies that 
only finitely many of the balls in the definition of
$\mathscr W(\tau)$ have radius greater than any given $\e>0$, and Theorem~\ref{thm:mtp} applies to them.
Moreover, the set $\mathscr W(\tau)$ contains no rational numbers. Indeed, if $x=a/b$, then
$|x-\beta|\ge1/(b\,q(\beta))$ for every good rational $\beta\ne x$, and this is larger than $q(\beta)^{-(1+\tau)}$
when $q(\beta)$ is sufficiently large, 
so that  $x$ indeed lies in only finitely many of the balls.
Finally, since the radii $r_\beta$ decrease in $\tau$ when $q(\beta)\ge2$, we have
\begin{equation}\label{eq:Wmono}
\mathscr W(\tau_1)\subset\mathscr W(\tau_2)\qquad\hbox{for $\tau_1\ge\tau_2\ge1$.}
\end{equation}

\begin{lem}\label{lem:Wdominant}
For $\tau>1$, every $x\in\mathscr W(\tau)$ satisfies \eqref{eq:dominant} for infinitely many $n$.
\end{lem}

\begin{proof}
By the above remark, $x\notin\Q$, and by definition,
$$
|x-\beta|<r_\beta= q(\beta)^{-(1+\tau)}(\log q(\beta))^{-(1+\tau)/2}
$$
for infinitely many good $\beta$. Since only finitely many good
rationals have a given denominator, $q(\beta)\to\infty$ along these $\beta$. As in Lemma~\ref{l:well}, $\beta=p_n/q_n$ for some convergents
$p_n/q_n$ and 
$$
a_{n+1}>q_n^{\tau-1}(\log q_n)^{(1+\tau)/2}-2.
$$
Since $q_n\to\infty$, this gives the first bound in \eqref{eq:dominant}.
By \eqref{eq:Sigmarho} and the definition of $\mathscr R$, we have $\Sigma_n(x)=\Sigma(\beta)\le(\log q_n)^2$, and this is at most $a_{n+1}^{1/2}$ for large $n$, because $a_{n+1}\ge q_n^{\tau-1}$.
This gives the second bound in \eqref{eq:dominant}.
\end{proof}

\begin{lem}\label{lem:Wstar}
Let $\tau>1$ and $s=2/(1+\tau)$. Then:
\begin{enumerate}
\item[(a)] for every open interval $J$,
$$
\mathcal H^s\bigl(J\cap\mathscr W(\tau)\bigr)=\infty;\qquad\hbox{in particular,}\qquad
\dim_H\bigl(J\cap\mathscr W(\tau)\bigr)\ge\frac2{1+\tau};
$$
\item[(b)] $\mathscr W(\tau)$ is a dense $G_\delta$-subset of $\R$.
\end{enumerate}
\end{lem}

\begin{proof}
Let $\rD^*$ be the set of $x\in \rD$ satisfying:
\begin{itemize}
\item $\log q_m(x)\le H\,m$ for sufficiently large $m$ (cf. Proposition~\ref{p:cont}(a)),
\item $a_{m+1}(x)> H\, m$ for infinitely many $m$ (cf. Proposition~\ref{p:cont}(d)).
\end{itemize}
According to Lemma~\ref{lem:generic} and Proposition~\ref{p:cont},
the set $\rD^*$ has full measure.
Then for $x\in \rD^*$, its convergents  $p_m/q_m$ are distinct
with $(p_m,q_m)=1$ and, by \eqref{CF1}, \eqref{CF3} and since $a_{m+1}>Hm\ge\log q_m$, satisfy
$$
\Bigl|x-\frac{p_m}{q_m}\Bigr|<\frac1{a_{m+1}q_m^2}<q_m^{-2}(\log q_m)^{-1},
$$
for infinitely many $m$.
Furthermore, we check that $p_m/q_m\in\mathscr R$ for large $m$.
Indeed, by \eqref{eq:Sigmarho} and the definition of $\rD$, 
$$
\Sigma(p_m/q_m)=\Sigma_m(x)\le\Gamma_{q_m}(x)\le(\log q_m)^2
$$
when $m$ is sufficiently large. Also since
$p_m/q_m\to x$ and $q_m\to\infty$, we have $|p_m/q_m|\le|x|+1\le q_m$ for large
$m$. Since $r_\beta^s=q(\beta)^{-2}(\log q(\beta))^{-1}$, this verifies that 
$$
\rD^*\subset \limsup_{\beta\in\mathscr R}B\bigl(\beta,\, r_\beta^s \bigr).
$$
Hence, Theorem~\ref{thm:mtp},
applied to the balls $B(\beta,r_\beta)$, $\beta\in\mathscr R$, gives $\mathcal H^s(J\cap\mathscr W(\tau))=\mathcal H^s(J)=\infty$, since $s<1$. This proves (a).

The set $\mathscr W(\tau)$ is a $G_\delta$-set, being a $\limsup$ of open balls, and it is dense by (a).
\end{proof}
Let us also introduce the set 
$$
\mathscr W^*(\tau):=
\mathscr W(\tau)\sm\bigcup_{\tau'>\tau}\rJ(\tau').
$$
Since 
$$
\bigcup_{\tau'>\tau}\rJ(\tau')=\bigcup_{m\ge1}\rJ(\tau+1/m)\quad\hbox{and}
\quad\mathcal H^s\bigl(\rJ(\tau+1/m)\bigr)=0
$$
because of \eqref{eq:w2}, it follows from Lemma~\ref{lem:Wstar}(a) that
\begin{equation}\label{eq:ww}
\mathcal H^s\bigl(J\cap\mathscr W^*(\tau)\bigr)=\infty.
\end{equation}

\subsection{Proof of the lower bounds}\label{ss:lowerbis}

Let $\mathcal V=J_u\times J_r\times J_\xi$ be a box as above. 
The map $F_1$ sends $\mathcal V$ diffeomorphically onto an open set. We choose a box $\mathcal V'=J_u'\times J_r'\times J_x'$, where $J_u'\subset J_u$ is an open arc and $J_r',J_x'$ are bounded open intervals, with
$\overline{\mathcal V'}\subset F_1(\mathcal V)$. Since $F_1$ is a diffeomorphism and the map $(u,r,\xi)\mapsto\Lambda(u,r,\xi)$ is bi-Lipschitz on
$\overline{\mathcal V}$, the map $\Psi(u,r,x):=\Lambda\bigl(F_1^{-1}(u,r,x)\bigr)$ is bi-Lipschitz on $\overline{\mathcal V'}$. In
the coordinates $(u,r,x)$, we have from \eqref{eq:slopes},
$$
\vartheta_1=x,\qquad \vartheta_j=x+w_j(u,r),\quad w_j(u,r):=\zeta_j(u)\,r^{-2}\quad(2\le j\le N).
$$
For a fixed $x\in\R$, let 
$$
\rL^x:=\{(u,r)\in J_u'\times J_r':\; x+w_j(u,r)\in\rD\;\; \hbox{for $2\le j\le N$}\}.
$$
For fixed $u\in J_u'$ and $j\ge2$, since
$\partial w_j/\partial r=-2\zeta_j(u)r^{-3}\ne0$, the map $r\mapsto x+w_j(u,r)$ is a $C^1$-diffeomorphism on $J_r'$. 
Therefore, it follows from Lemma~\ref{lem:generic}
that $\{r\in J_r':\ (u,r)\in\rL^x\}$ has full measure in $J_r'$ for every $u$. In particular, $|\rL^x|=|J_u'|\,|J_r'|>0$ and 
$$
\dim_H\rL^x=2.
$$
To pass from the slices $\rL^x$ to the whole set, we use the following form of Marstrand's slicing theorem
\cite[Lemma~1.4(b)]{KM}: \emph{if $A\subset\R^a$ is a Borel set with $\dim_H A\ge\alpha$, and $C\subset\R^a\times\R^b$
satisfies $\dim_H\bigl(C\cap(\{y\}\times\R^b)\bigr)\ge\beta$ for every $y\in A$, then $\dim_H C\ge\alpha+\beta.$} 

\begin{proof}[Proof of the lower bound in Theorem~\ref{thm:hd}(a)]
Let 
$$
Y:=J_x'\cap\mathscr W(\tau)\qquad\hbox{and}\qquad
\rL:=\bigl\{(u,r,x)\in J_u'\times J_r'\times Y:\ (u,r)\in\rL^x\bigr\}.
$$
Suppose that $(u,r,x)\in\rL$ and $\Lambda=\Psi(u,r,x)$. Then $\vartheta_1=x$ is irrational
and $\vartheta_j\in\rD$ for $j\ge2$. By Lemma~\ref{lem:Wdominant}, $\vartheta_1$ satisfies \eqref{eq:dominant} for
infinitely many $n$, and Proposition~\ref{prop:fullnoparity} gives $\rS^\gamma(\Lambda)=[-\infty,+\infty]$.
By Lemma~\ref{lem:Wstar}(a), 
$$
\dim_H Y\ge2/(1+\tau),
$$
and for $x\in Y$, 
$$
\dim_H (\rL\cap (\R^2\times\{x\}))=\dim_H \rL^x=2.
$$
Hence, from Marstrand's slicing theorem,
$$
\dim_H\rL\ \ge\  2+ 2/(1+\tau).
$$
Since $\Psi$ is bi-Lipschitz, the same bound holds for the set $\Psi(\rL)$, which is contained in the set of 
$\Lambda$ such that $\rS^\gamma(\Lambda)=[-\infty,+\infty]$.
By \eqref{eq:inc1}, this gives the lower bounds for both sets in (a).
\end{proof}

\begin{proof}[Proof of the lower bound in Theorem~\ref{thm:hd}(b)--(c)]
By \eqref{eq:inc} in Remark~\ref{rem:incl}, it remains to estimate $\dim_H\X(\gamma)$. Let
$$
Y^*:=J_x'\cap\mathscr W^*(\tau)\qquad\hbox{and}\qquad
\rL^*:=\bigl\{(u,r,x)\in J_u'\times J_r'\times Y^*:\ (u,r)\in\rL^x\bigr\}.
$$
In view of \eqref{eq:ww}, the same argument as above gives that
$$
\dim_H\rL^*\ \ge\  2+ 2/(1+\tau).
$$
Also, we know from part (a) that for $\Lambda\in \Psi(\rL^*)\subset \Psi(\rL)$,
$\rS^\gamma(\Lambda)=[-\infty,+\infty]$.
Now let
$\gamma'>\gamma$, and choose $\tau''>\tau$ with $1-1/\tau''<\gamma'$. Then it follows from the definition of $\mathscr W^*(\tau)$
that $\vartheta_1\notin\rJ(\tau'')$.
For $j\ge2$ since $\vartheta_j\in\rD$, it follows from Lemma~\ref{lem:Dnotapprox} that  $\vartheta_j\notin\rJ(\tau'')$. 
Hence, by Lemma~\ref{lem:small}, 
$$
|E(\Lambda,t)|\ll_\Lambda t^{1-1/\tau''}=o(t^{\gamma'}),
$$
so that $\rS^{\gamma'}(\Lambda)=\{0\}$.
This verifies that $\Psi(\rL^*)\subset \X(\gamma)$ and gives the lower bounds in (b) and (c).
\end{proof}

\begin{proof}[Proof of the lower bound in Theorem~\ref{thm:hd}(d)]
By Lemma~\ref{lem:Wstar}(b), the sets $\mathscr W(k)$, $k\ge2$, are dense $G_\delta$-subsets of $\R$.
By the Baire category theorem,
$\mathscr W_\infty:=\bigcap_{k\ge2}\mathscr W(k)$ is also a dense $G_\delta$-set. In particular, 
 we can choose $\vartheta^\star\in J_x'\cap\mathscr W_\infty$.
 Note that $\vartheta^\star$ is irrational, since $\mathscr W(2)$ contains no rational numbers.
By \eqref{eq:Wmono}, $\vartheta^\star\in\mathscr W(\tau)$ for every $\tau>1$.
Consider a lattice $\Lambda:=\Psi(u,r,\vartheta^\star)$
with $(u,r)\in\rL^{\vartheta^\star}$.
Let $\gamma\in(0,1)$ and $\tau=1/(1-\gamma)$. By Lemma~\ref{lem:Wdominant}, $\vartheta^\star$ satisfies \eqref{eq:dominant} for infinitely many $n$,
and Proposition~\ref{prop:fullnoparity} shows that $\Lambda\in\X^{\otimes}$ and $\rS^\gamma(\Lambda)=[-\infty,+\infty]$.
Since $\gamma\in(0,1)$ is arbitrary, $\eta(\Lambda)=1$. Since $\Psi$ is bi-Lipschitz, these lattices $\Lambda$ form a set of dimension
$\dim_H\rL^{\vartheta^\star}=2$.
\end{proof}

\section{Polygons with rational sides}\label{sec:nonotimes}
In this section, we prove Proposition~\ref{prop:nonotimes}.

\begin{lem}\label{lem:mean}
For every $\Lambda\in\X$,
$$
\int_0^TE(\Lambda,t)\,dt\ =\ O_{\Lambda,B}(T)\qquad\hbox{as $T\to\infty$.}
$$
\end{lem}

\begin{proof}
Let $g(t,x):=\chi_{tB}(x)$ and $G_T(x):=\int_0^T g(t,x)\, dt$. Then
$$
\int_0^T\#(\Lambda\cap tB)\,dt=
\int_0^T \left(\sum_{v\in\Lambda} g(t,v)\right)\, dt
=\sum_{v\in\Lambda}G_T(v),
$$
and
$$
\int_0^T\vol(tB)\,dt= \int_0^T \int_{\R^2} g(t,x)\, dx\,dt=
\int_{\R^2}G_T(x)\,dx.
$$
Let $\Pi$ be a fundamental parallelogram of $\Lambda$ centered at $0$. Since $\Lambda$ is unimodular, this gives:
\begin{equation}\label{eq:meansum}
\int_0^TE(\Lambda,t)\,dt=\sum_{v\in\Lambda}\int_{v+\Pi}\bigl(G_T(v)-G_T(x)\bigr)\,dx.
\end{equation}
Let $C_i$ be the cone over the $i$-th side of $B$ centered at the origin,
so that
$$
B\cap C_i=C_i\cap\{x:\, \langle x,\nu_i\rangle\le c_i\}.
$$
Then $G_T(x)=T-\langle x,\nu_i\rangle/c_i$ on $C_i\cap TB$ and 
$G_T=0$ on $\R^2\sm TB$.
When the tile $v+\Pi$ does not meet $\partial(TB)$ or one of the $M$ segments joining $0$ to the vertices of $TB$, the function $G_T$ is affine on 
$v+\Pi$. In this case, since $\Pi=-\Pi$,
$$
\int_{v+\Pi}\bigl(G_T(v)-G_T(x)\bigr)\,dx=0.
$$
Hence, the number of nonzero terms in \eqref{eq:meansum} is $O(T)$, and each of them is $O(1)$. This implies the lemma.
\end{proof}

\begin{proof}[Proof of Proposition~\ref{prop:nonotimes}]
We write $E(t):=E(\Lambda,t)$. 
Since $\Lambda\notin\X^{\otimes}$, one of the sides of $B$ is parallel to a primitive vector $w\in\Lambda$. 
Then $\Lambda$ is contained in a family of equally spaced lines parallel to $w$, and it meets each of them in a
coset of $\Z w$. Hence, there is an arithmetic progression $t_k\to\infty$ such that the corresponding side of $t_kB$ lies on one of
these lines. This side is a segment of length $\asymp t_k$, so it contains $\gg t_k$ points of $\Lambda$, and these points do not belong to $tB$ for $t<t_k$. 
Therefore, there exists $c>0$ such that
\begin{equation}\label{eq:jump}
E(t_k)-\lim_{t\to t_k^-} E(t)\ \ge\ c\, t_k\qquad\hbox{for all sufficiently large $k$.}
\end{equation}
On the other hand, when a parameter $\tau>0$ is chosen sufficiently small,
for $s,t\in [T,2T]$ with $s<t<s+\tau$,
\begin{equation}\label{eq:Fdrop}
E(t)-E(s)\ \ge -\vol(B)\,(t^2-s^2) \ge\ -c\, T/4.
\end{equation}
Let $K>0$ and suppose that $E(t)\ge-K\phi(t)$ for $t\ge T_0$.
Take $\e\in (0,c/2)$. Since $\phi(t)=o(t)$, we have $K\phi(t)\le\e T$ for all $t\in[T,2T]$, provided that $T$ is sufficiently large.
In particular,
\begin{equation}\label{eq:e_low}
E(t)\ge -\e T\qquad \hbox{for $t\in [T,2T]$.}
\end{equation}
For $t_k\in[T,2T-\tau]$, \eqref{eq:jump} gives
$$
E(t_k)\ge c\, t_k-\e T\ge c\, T/2.
$$
Then by \eqref{eq:Fdrop},
$$
E(t) \ge c\, T/4\qquad\hbox{for $t\in [t_k,t_k+\tau]$. }
$$
There are $\gg T$ such intervals, and they are disjoint when $\tau$ is chosen sufficiently small.
Hence, it follows from \eqref{eq:e_low} that 
$$
\int_T^{2T}E(t)\,dt\ \ge\ c'\,T^2-\e T^2
$$
for some $c'>0$ independent of $\e$. When $\e$ is sufficiently small,
this contradicts Lemma~\ref{lem:mean}. Since $K$ is arbitrary, this 
proves that $-\infty\in\rS_\phi(\Lambda)$.
A similar argument also gives $+\infty\in\rS_\phi(\Lambda)$.
Finally,  it follows from Lemma~\ref{prop:interval}
that $\rS_\phi(\Lambda)=[-\infty,+\infty]$.
\end{proof}

\end{document}